%% file: main.tex
\documentclass[a4paper,11pt,english]{amsart}

\usepackage{lmodern}
\usepackage{hyphenat}
\usepackage[numbers]{natbib}
\usepackage[utf8]{inputenc}
\usepackage{textcomp}
\usepackage[OT1]{fontenc}
\usepackage[text={16cm,23cm},left=20mm,right=20mm,top=20mm,bottom=24mm,centering,vcentering]{geometry}
\usepackage[english]{babel}
\usepackage{romanbar}
\usepackage{anyfontsize}
\usepackage{microtype}
\usepackage{amsmath,amsfonts,amssymb,amsthm}
\usepackage{dsfont}
\usepackage{stmaryrd} 
\usepackage{relsize}
\usepackage[svgnames]{xcolor}
\usepackage{mathrsfs}
\usepackage{mdframed}
\usepackage{subcaption}
\usepackage{enumitem}
\usepackage{ tipa }
\usepackage{setspace}
\usepackage{graphicx}

\usepackage{float}
\usepackage{framed}

\usepackage{pgf, tikz}

\usepackage{comment}
\usepackage{appendix}

\usepackage{chngcntr}

\usepackage{hyperref}

\usepackage{cleveref}

\theoremstyle{plain}

\usepackage{tikz}
\usetikzlibrary{matrix,arrows}
\usepackage{tikz-cd}
\usetikzlibrary{cd}
\usepackage{comment}

\newtheorem{theoreme}{Theorem}

\newtheorem{prop}[theoreme]{Proposition}
\newtheorem{lem}[theoreme]{Lemma}
\newtheorem{cor}[theoreme]{Corollary}
\newtheorem{defin}[theoreme]{Definition}
\newtheorem{ex}[theoreme]{Example}

\newtheorem{thmA}{Theorem}

\newenvironment{rem}{\emph{Remark:}}{}

\newcommand{\Sum}{\mathlarger{\sum}}

\newcommand{\R} {\mathbb{R}}
\newcommand{\Z} {\mathbb{Z}}
\newcommand{\N} {\mathbb{N}}

\newcommand{\Q} {\mathbb{Q}}
\newcommand{\F} {\mathbb{F}}

\newcommand{\oo}{\mathscr{O}_L}

\newcommand{\ens}{ \ \vert \ }
\newcommand{\sgn}{ \operatorname{sgn} }

\newcommand{\p}{\mathfrak{p}}
\newcommand{\q}{\mathfrak{q}}
\newcommand{\PP}{\mathcal{P}}
\newcommand{\EE}{\mathcal{E}}
\newcommand{\BB}{\mathcal{B}}
\newcommand{\SSS}{\mathcal{S}}

\newcommand{\GL}{\operatorname{GL}}

\newcommand{\floor}[1]{\left\lfloor #1 \right\rfloor}

\pgfkeys{/pgf/number format/use comma,/pgf/number format/.cd,1000 sep={\,}}

\title{ Carmichael polynomials for Drinfeld modules}
\author{Alexis Lucas}
	\address{Institute of Mathematics, Faculty of Mathematics and Informatics, Vilnius University, Naugarduko 24,
		LT-03225 Vilnius, Lithuania}
	\email{alexis.lucas@mif.vu.lt}

\begin{document}

\address{}
\email{}
\date{\today}

\begin{abstract}

The purpose of this paper is to introduce the notion of Carmichael polynomial for Drinfeld modules.  The natural approach will be using the notion of $L$-series associated with Drinfeld modules, following the construction in the setting of elliptic curves. Then, we prove certain prime number theorems for arithmetic progressions and a Brun-Titchmarsh theorem for non-CM Drinfeld modules, which allows us to prove the infinitude of Carmichael polynomials for non-CM Drinfeld modules.

\end{abstract}


\maketitle
\tableofcontents
\vspace{-8 pt}

\section*{Introduction}

We call a composite positive integer a pseudoprime number if it satisfies the Fermat criterion. The first known examples are 561, 1105, 1729, 2465.  Studied by R. Carmichael \cite{Carmichaeloriginal} in 1910, and since then called Carmichael numbers, the question on their infinitude has naturally raised. This question was solved in 1998 by W. Alford, A. Granville, C. Pomerance \cite{Carmichael}, which were able to give effective bounds on their numbers.

The notion of pseudoprimes has then been developed in different settings, roughly speaking under the existence of Fermat primality tests.

That was the case for elliptic curves, where the notion of Carmichael number for an elliptic curve was introduced by \cite{gordon} and developed, among other works, by Silverman \cite{Silverman} and Wright \cite{wright}, and the latter solved the question of infinitude of such numbers for CM elliptic curves.

Similarly, this notion was developed and solved by Hsu \cite{Hsu-Carmichael} for polynomials in positive charateristic, using the so-called Carlitz module.

The goal of this work is to introduce the notion of Carmichael polynomials for Drinfeld modules, and to prove their infinitude in the non CM case, deeply generalizing the case of the Carlitz module.

Let us give more details of the statements.\\

\noindent\textbf{The classical setting}

Let $p$ be a prime number. Fermat's little theorem states that
$$
x^p\equiv x\pmod{p}, \forall x\in \Z.
$$
A composite integer $m\in \Z$ is called a Carmichael number if we can replace $p$ by $m$ in Fermat's little theorem, i.e.,
$$x^m\equiv x\pmod{m}, \forall x\in \Z.$$
In a remarkable proof, Alford, Granville and Pomerance \cite{Carmichael} were able to prove that there exist infinitely many Carmichael numbers. The power of their paper is that their proof vastly generalizes into different settings, notably for elliptic curves and for polynomials in positive characteristic, both having the following same main ingredient: a Prime number theorem for primes in arithmetic progressions. \\

\noindent\textbf{The case of elliptic curves}

Silverman \cite{Silverman} introduced, for an elliptic curve defined over $\Q$, the notion of elliptic Carmichael number as follows, extending the definition of Gordon \cite{gordon} that was only for CM elliptic curves. Let $E$ be an elliptic curve defined over $\Q$, and let $p$ be a prime of good reduction. We have
$$\#E (\Z/p \Z)=p+1-a_p,$$
where $a_p$ is called the trace of the Frobenius of $E(\Z/ p\Z)$.
Then Fermat's little theorem can be stated as

$$[p+1-a_p].P\equiv 0\pmod{p}, \forall P\in E(\Z/p\Z).$$
Roughly speaking, the goal is to look at composite number $m$ such that the previous equality is still valid by replacing $p$ with $m$. To this end, we need to extend the quantity $a_p$ to more general $a_m$, and we use the $L$-function of $E$ to this end. Denote this $L$-function as
$$L(E,s)=\sum\limits_{n\geq 0} \dfrac{a_n}{n^s}.$$
Let $n$ be a positive integer such that $E$ has good reduction at all primes $p$ dividing $n$. Then, $n$ is called elliptic Carmichael number for $E$ if 
$$[n+1-a_n].P\equiv0\pmod{n}, \forall P\in E(\Z/n\Z).$$

Following the seminal definition of Gordon, Wright \cite{wright} proved that  there exist infinitely many Carmichael elliptic numbers simultaneously for all elliptic curves considered by Gordon (i.e. CM elliptic curves satisfying additional conditions).

Note that in full generality, it is proved that there does not exist any elliptic Carmichael number simultaneously for all elliptic curves, and the question the infinitely many elliptic Carmichael numbers for fixed elliptic curve (as defined by Silverman) is still open.\\

\noindent\textbf{The case of polynomials over finite fields}

We switch to the function fields setting. Denote by $A=\F_q[t]$, $\tau:x\mapsto x^q$ the Frobenius map, and consider the ring of polynomials in the variable $\tau$ with coefficients in $A$, denoted by $A\{\tau\}$, where the multiplication rule given by
$$\tau a=a^q\tau, \forall a\in A.$$

Let $\phi:A\rightarrow A\{\tau\}$ a Drinfeld module of rank $r_\phi$ (see Definition \ref{def : drinfeldmodule}). For $\p$ a prime of $A$, it endows $\F_\p:=A/\p A$ with a new structure of $A$-module, denoted by $\phi(\F_\p)$. Moreover, in this setting, we can consider the monic generator of the Fitting ideal of $A$, $|\phi(\F_\p)|$, which is a monic polynomial of degree $\deg \p$, thus can be denoted $ |\phi(\F_\p)|=\p-r_{\p,\phi}$ for a certain polynomial $r_{\p,\phi}$. Moreover, since the Fitting ideal is included in the annihilator of $\phi(\F_\p)$, it gives us the following Fermat's little theorem for Drinfeld modules:
$$\phi_{\p-r_{\p,\phi}}(x)\equiv 0\pmod{\p}, \forall x\in A.$$

It is then natural, exactly as for the elliptic curves, to ask whether we can replace $\p$ by any composite polynomial. The only obstacle to overcome is to extend the element $r_{m,\phi}$ to general polynomials using, and similarly to elliptic curves, we use the $L$-series of $\phi$ (see Definition \ref{def : Lseries}).

In particular (see Example \ref{ex : carlitz}), if we consider the Carlitz module $C$, then we have $|C(\F_\p)|=\p-1$ for all $\p$. That gives us the following equivalences:

\begin{center}
\begin{tabular}{cccccc}
        Elliptic curves & $p\in \Z$  &$\#E(\F_p)=p+1-a_p$  & $[n+1-a_n].P\equiv 0\pmod{m}, \forall P\in E(\Z/ n\Z)$  \\ 
         &$\vert$  &$\vert$ &$\vert$  \\
       
        Drinfeld modules & $\p \in A^+$  &$|\phi(\F_\p)|=\p-r_{\p,\phi}$& $\phi_{m-r_{m,\phi}}(x)\equiv 0\pmod{m}, \forall x\in A$    \\ 
           &$\vert$ &$\vert$  &$\vert$  \\
          
        Carlitz module & $\p \in A^+$ &  $|C(\F_\p)|=\p-1$& $C_{m-1}(x)\equiv 0\pmod{m}, \forall x\in A$   
\end{tabular} 
\end{center}
 Hsu \cite{Hsu-Carmichael} proved that there exist infinitely many $C$-Carmichael polynomials. In this text, we extend the work of Hsu to general Drinfeld modules. Denote by $\operatorname{Cmp}_\phi(N)$ the number of $\phi$-Carmichael polynomials of degree at most $N$. The main result of this paper is the following.

\begin{thmA}[see Corollary \ref{cor:final}] Let $\phi$ be a non-CM Drinfeld module. There exists a minimal positive integer $C_\phi$ depending on $\phi$, such that for all
$0<\epsilon<\dfrac{1}{2r_\phi^2}$ and $N$ large enough, we have
$$\operatorname{Cmp}_\phi(N)\geq q^{\frac{N}{C_\phi}\epsilon}.$$
In particular, there exist infinitely many $\phi$-Carmichael polynomials.
    
\end{thmA}
It is then natural to ask if there exist universal Carmichael polynomials for Drinfeld modules, i.e.,  polynomials that are $\phi$-Carmichael for all Drinfeld modules simultaneously. We answer to the negative.

\begin{thmA}[see Theorem \ref{th :universal}]
    No universal Carmichael polynomial for Drinfeld modules exists.
\end{thmA}
Finally, we extend the notion of Carmichael polynomials into two different settings. Firstly, we study the notion of Carmichael polynomials for the $z$-deformation of $\phi$ (see Definition \ref{defi : zdeformation}). Next, extend to the notion of Carmichael ideals of the ring of integers $\oo$ of a finite extension $L/\F_q(\theta)$, and we prove the following result.
\begin{thmA}[see Corollary \ref{cor : finitezcarmichael} and Theorem \ref{prop : idealcarhicmael}] Let $\phi$ be an $A$-Drinfeld module defined over $A$.
\begin{enumerate}
    \item A prime polynomial is $\widetilde{\phi}$-Carmichael if and only if it divides all of the $\tau$-coefficients of $\phi_\theta-\theta$. In particular, there exists a finite number of $\widetilde{\phi}$-Carmichael polynomials.
    \item For any finite extension $L/K$, there exist infinitely many $\phi$-Carmichael ideals in $\oo$.
    \end{enumerate}
\end{thmA}

\noindent\textbf{Organization of the article}

The article is divided into five sections and an Appendix.
In Section \ref{sec : notation}, we introduce all the necessary background on Drinfeld modules. In Subsection \ref{subsec : carmichael}, we introduce the notion of Carmichael polynomial for Drinfeld modules, and give a Korselt criterion in this setting.

In Section \ref{sec : analytical}, we introduce some distribution functions for Drinfeld modules and give estimates of their behavior.

In Section \ref{sec : carmichael}, we study the number of Carmichael polynomials for Drinfeld modules. The main result of the paper appears in Subsection \ref{subsec : infinitude}.

 In Section \ref{sec : generalization}, we study some generalizations of Carmichael polynomials for Drinfeld modules. In Subsection \ref{subsec : universal}, we study the existence of polynomials that are Carmichael for different Drinfeld modules simultaneously. Finally in Subsection \ref{subsec : finiteextension}, we extend the notion of Carmichael polynomials to Carmichael ideals for Drinfeld modules, for ideals of the ring of integers of finite fields extension of $\F_q(\theta)$.
 
 Finally, in the Appendix, we prove the estimates  of Section \ref{sec : analytical} .\\

\noindent\textbf{Acknowledgments}

The author thanks Bruno Angles for suggesting this project and for constant interesting discussions and sharing of ideas. The author also thanks Joaquim Cera Da Conceicao for pointing out a mistake in a preliminary version.

\noindent\textbf{AI Disclosure}

No AI tools were used to design, write or revise this work.

\section{Notation}\label{sec : notation}
We keep the notation of the Introduction, and we introduce the following:
\subsection{Drinfeld modules}
\begin{itemize}
\item $K=\F_q(\theta)$ : the field of rational functions in the variable $\theta$,
\item $v_\infty$ : the valuation associated with the degree over $K$, i.e., $v_\infty(\theta^{-1})=1$,
\item $K_\infty=\F_q((\theta^{-1}))$ : the ring of power in the variable $\theta^2$ with coefficients in $\F_q$,
\item $\mathcal{P}$ : the set of prime polynomials (i.e. irreducible  and monic polynomials) of $A$,
\item $\mathcal{P}_N$ : the set of primes of degree $N$,
\item $\mathcal{P}(m)$ : the set of prime divisors of a polynomial $m\in A$,
$\tau: A\rightarrow A, x\mapsto x^q$: the Frobenius map,
\item $\# S$ : the cardinality of a finite set $S$,
\item $\F_\p=A/\p A=\F_{q^{\deg \p}}$ : the residue field associated with a prime $\p$ of $A$,\\
\item $\overline{\F}_q$ : an algebraic closure of $\F_q$,
\item $\varphi(d):=\#(A/dA)^\times$ for $d\in A-\{0\}$,
\item  Given $x=\sum\limits_{n\geq -m }a_n\theta^{-n}\in K_\infty$, with $a_{-m}\in \F_q^\ast$, we denote by $\sgn(x):=a_m$. We say that $x$ is monic if $\sgn(x)=1$,
\item $A^+$ : the set of monic polynomials,
\item $a\wedge b$ : the gcd of two polynomials $a,b\in A$.
\end{itemize}

Let $M$ a finitely generated and torsion $A$-module. By the structure theorem of finite modules over principal ideals domain, there exists an isomorphism of $A$-modules
    $$M\simeq A/m_1A\times\ldots \times A/m_s A$$ with $m_1,\ldots, m_s\in A^+$ such that $m_1\vert \ldots \vert m_s$. These polynomials $m_1,\ldots, m_s$ are called the invariant factors of $M$.
    In particular, $m_s$ is the monic generator of the annihilator of $M$, defined by
    $$\operatorname{Ann}_A(M):=\{x\in A\ens x.a=0, \forall a\in M\}.$$
    \begin{defin} With the previous notation.\begin{enumerate}
        
    \item We define the monic generator of the Fitting ideal of $M$ as the quantity 
    $$|M|:=m_1.\ldots .m_s\in A.$$
    \item We define the monic generator of the annihilator of $M$ as the quantity 
    $$\mu(M):=m_s\in A.$$
    
    \end{enumerate}
    \end{defin}
 
    From the definitions, we deduce that $\mu(M)$ divides $|M|$, with equality if and only if $M$ is a cyclic $A$-module.

\begin{defin}\label{def : drinfeldmodule} A Drinfeld $A$-module defined over $A$ (shortly a Drinfeld module in the following) is an $\F_q$-algebra homomorphism $\phi:A\rightarrow A\{\tau\}$, completely determined by the image of $\theta$, given by
$$\phi_\theta=\theta+\sum\limits_{i=1}^{r_\phi} \phi_{\theta,i}\tau^i,$$
where $\phi_{\theta,i}\in A, i=1,\ldots, r_\phi$, $r_\phi>0$ and $\phi_{\theta,r_\phi}\neq 0$.
The quantity $r_\phi$ is called the rank of $\phi$.
\end{defin}

In particular, if $M$ is an $A$-algebra, then we can provide  $M$ with a new $A$-module structure, denoted by $\phi(M)$, where the $a$-action is given by
$$a.m=\phi_a(m), \forall a\in A, m\in M.$$ 
In the following, we will be interested by $M=\F_\p$ for $\p$ a prime of $A$. We have the following result.
\begin{lem}\label{prop : fitting} Let $\p$ be a prime of $A$. Then $|\phi(\F_\p)|\in \operatorname{Ann}_A \phi(\F_\p)$, and
        $$\deg|\phi(\F_\p)|=\deg \p.$$
\end{lem}
\begin{proof}
    The first assertion is from the definitions. We prove the second. Since the Frobenius acts as the identity over $\F_q$, we obtain that $\phi(\F_\p)$ is an $\F_q$-vector space for the classical multiplication, and
    $$q^{\deg |\phi(\F_\p)|}=q^{\dim_{\F_q} \phi(\F_\p)}=q^{\dim_{\F_q} \F_\p}=q^{\deg \p},$$
    which concludes the proof.
\end{proof}

By Lemma \ref{prop : fitting}, we denote by 
\begin{equation}\label{eq : restefitting} \p=|\phi(\F_\p)|+r_{\p,\phi},\end{equation}
where $r_{\p,\phi}\in A$ and $\deg r_{\p,\phi}<\deg \p $. Then, we can use this polynomial $r_{\p,\phi}$ to write down the Taelman $L$-series associated with $\phi$, defined as follows. First, for $a\in A$, we set
\begin{equation}\label{eq : definitionrm}r_{a,\phi}:=\prod\limits_{\p\vert a} r_{\p,\phi}^{v_\p(a)}.\end{equation}

\begin{defin}\label{def : Lseries}
    The $L$-series associated with $\phi$ is defined as the following Euler product:
    $$L(\phi,A,1)=\prod\limits_{\p} \dfrac{\p}{|\phi(\F_\p)|}\in K_\infty^\ast,$$
    where the product runs through the primes of $A$.
\end{defin}

\begin{lem}\label{lem : convergenceseries}
    The sum $\sum\limits_{a\in A^+} \dfrac{r_{a,\phi}}{a}$ converges in $K_\infty$.
\end{lem}

\begin{proof} The proof can be found in \cite[Remark 1]{units}, but we give a proof for the convenience of the reader. From the Hasse-Weil for Drinfeld modules (see \cite[Theorem 4.2.7]{Papikian}), we have for all primes $\p$ 
    $$\deg r_{\p,\phi}\leq \dfrac{r-1}{r}\deg \p,$$
    i.e.,
    $$v_\infty\left(\dfrac{r_{\p,\phi}}{\p}\right)=\deg \p-\deg r_{\p,\phi}\geq \dfrac{\deg \p}{r}.$$
    We deduce that for $a\in A^+$
    $$v_\infty\left(\dfrac{r_{a,\phi}}{a}\right)=\sum\limits_{\p\vert a} v_\p(a)v_\infty\left(\dfrac{r_{\p,\phi}}{\p}\right)\geq \dfrac{1}{r}\sum\limits_{\p\vert a} v_\p(a)\deg \p=\dfrac{\deg a}{r}.$$
    We deduce
    $$\lim\limits_{\deg a\rightarrow +\infty} v_\infty\left(\dfrac{r_{a,\phi}}{m}\right)=+\infty,$$
    which concludes the proof.
\end{proof}

Then by lemma \ref{lem : convergenceseries} and using Equation \eqref{eq : restefitting}, we write the local factor as
$$\dfrac{\p}{|\phi(\F_\p)|}=\dfrac{\p}{\p-r_{\p,\phi}}=\left(1-\dfrac{r_{\p,\phi}}{\p}\right)^{-1}.$$
Then, expanding the Euler product defining the $L$-series, we obtain
$$\begin{aligned}L(\phi,A,1)=\prod\limits_{\p}\left(1-\dfrac{r_{\p,\phi}}{\p}\right)^{-1}=\sum\limits_{a\in A^+}\dfrac{r_{a,\phi}}{a}.\end{aligned}$$

\begin{ex}\label{ex : carlitz}
    Consider the Carlitz module $C$ given by
    $$C_\theta=\theta+\tau.$$
    By \cite[Proposition 5.6.9]{Goss}, we have 
    $$r_{\p,C}=1, \forall \p \in \PP.$$
    Thus, 
    $$r_{m,C}=1, \forall m\in A-\{0\},$$
    and
    $$L(C,A,1)=\sum\limits_{a\in A^+}\dfrac{1}{a}.$$
\end{ex}

\subsection{Carmichael polynomials for Drinfeld modules}\label{subsec : carmichael}

By Lemma \ref{prop : fitting}, we have $\p-r_{\p,\phi}\in \operatorname{Ann}_A\left(\phi(\F_\p)\right)$. In particular, this gives the following Fermat's little theorem for Drinfeld modules
\begin{equation}\label{eq : fermatdrinfeld}
\phi_\p(x)\equiv \phi_{r_{\p,\phi}}(x)\pmod{\p}, \forall x\in A.\end{equation}
It is then natural to ask whether we can replace $\p$ by any polynomial $m\in A$ in this Fermat's little theorem, which leads to the following first definition of $\phi$-Carmichael polynomial.

\begin{defin}[Naive definition]\label{def : naive}
    We say that a reducible polynomial $m\in A$ is $\phi$-Carmichael if
    $$\phi_m(x)\equiv \phi_{r_{m,\phi}}(x)\pmod{m}, \forall x\in A,$$
    where $r_{m,\phi}\in A$ is defined in \eqref{eq : definitionrm}.
\end{defin}

We will see that the previous definition is too naive to be interesting.

\begin{prop} Assume that there exists $\p\in \mathcal{P}$ such that $|\phi(\F_\p)|=\p$. Then there exists infinitely many $\phi$-Carmichael polynomials.
\end{prop}

\begin{proof}
Let $\p$ be a prime such that $|\phi(\F_\p)|=\p$. We prove that for all $k\geq 1$, $\p^k$ is $\phi$-Carmichael.
To do this, since $|\phi(\F_\p)|=\p$, the $\phi$-Carmichael condition for $m=\p^k$ becomes
$$\phi_m(x)\equiv 0 \pmod{\p^k}, \forall x\in A,$$
which is trivially true by induction since
    $$\phi_{\p^k}(x)=\phi_{\p} \underbrace{\left({\phi_{\p^{k-1}}(x)}\right)}_{\in \p^{k-1} A}\in \p^kA.$$
\end{proof}

Thus, in many cases, we can find infinitely many ``trivial'' $\phi$-Carmichael polynomials if we authorize the naive Definition \ref{def : naive}. 
This leads us to the following natural definition of Carmichael polynomials for Drinfeld modules.

\begin{defin}[Final definition]\label{def : firstpossibility}
    A polynomial $m$ is called $\phi$-Carmichael if $m$ is square-free and 
    $$\phi_m(x)\equiv  \phi_{r_{m,\phi}}(x)\pmod{m}, \forall x\in A.$$
\end{defin}

\begin{rem}
   If $\phi=C$ is the Carlitz module, then $m\in A$ is $C$-Carmichael if $m$ is square-free and
    $$C_{m-1}(a)\equiv 0\pmod{m}, \forall a\in A,$$
    which coincide with the Definition given in \cite{Hsu-Carmichael}.
\end{rem}

In the following of this article, we work with Definition \ref{def : firstpossibility}.

\begin{prop}[Korselt's criterion]\label{prop : korseltcriteriadrinfeld}
   A polynomial $m$ is $\phi$-Carmichael if and only if $m$ is square-free and
    $$\mu(\phi(\F_\p))\vert m-r_{m,\phi}, \forall \p \in \mathcal{P}(m).$$
In particular, if
  $$\p-r_{\p,\phi}\vert m-r_{m,\phi}, \forall \p\in \PP(m),$$
  then $m$ is $\phi$-Carmichael
\end{prop}

\begin{proof}
    We prove the first assertion. Assume that $m$ is square-free. By the Chinese remainder theorem, we obtain the following equivalences:
    $$\begin{aligned}\phi_{m}(x)\equiv \phi_{r_{m,\phi}}(x)\pmod{m}&\Leftrightarrow \phi_{m-r_{m,\phi}}(x)\equiv 0 \pmod{\p}, \forall x\in A, \p\in \PP(m)\\
    &\Leftrightarrow m-r_{m,\phi}\in \operatorname{Ann}_A\left(\phi(\F_\p)\right), \forall \p\in \PP(m),\\
    &\Leftrightarrow \mu(\F_\p)\vert m-r_{m,\phi}, \forall \p\in \PP(m).
    \end{aligned}$$
    The second assertion is clear since $\mu(\F_\p)$ divides $|\phi(\F_\p)|$.
\end{proof}

In particular, in the following, we will construct infinitely many polynomials $m$ satisfying the second stronger condition of the Korselt criterion.

\begin{ex}
    Consider the Drinfeld module given by $\phi_\theta=\theta+\theta \tau+\tau^2$, and assume that $q=2$. Then the only $\phi$-Carmichael polynomial of degree one is
    $$\theta(\theta+1),$$
    there is no $\phi$-Carmichael polynomial of degree $2$, and the only $\phi$-Carmichael polynomial of degree $3$ is
    $$\theta(\theta+1)(\theta^2+\theta+1).$$
\end{ex}

\section{Analytic distribution}\label{sec : analytical}

To construct infinitely many polynomials satisfying the Korselt criterion, we will need to construct infinite families of prime polynomials satisfying suitable congruence properties. In this section, we introduce analogues of primes in arithmetic progressions for Drinfeld modules, to construct later these families of prime polynomials. 

\subsection{The classical setting}

We introduce the following counting functions on primes of $A$, where $N$ is a positive integer, $a,d\in A$ with $a\wedge d=1$, and $X\in \R$.

\begin{defin}\label{defin : basicsanalyticfunctions} We consider the following sets:
$$\begin{aligned}
\pi(N)&:= \left\{ \p\in \mathcal{P}, \deg \p=N\right\}=\PP_N,\\
    \pi(N,d,a)&:=\left\{ \p \in \mathcal{P}, \deg \p=N, \p\equiv a\pmod{d}\right\}.\\
\end{aligned}$$
\end{defin}

 The Prime Number theorem for polynomials (see, for example, \cite[ Theorem 2.2]{Rosen}) states that 

\begin{equation}\label{th : primenumbertheorem}
\dfrac{q^N}{N}-q^{\frac{N}{2}}< \#\pi(N)\leq \dfrac{q^N}{N}.
\end{equation}
The Prime Number theorem for arithmetic progressions (see, for example, \cite[Theorem 4.8]{Rosen}) states that
\begin{equation}\label{th : arithmetic} 
\dfrac{q^N}{\varphi(d)N}-\dfrac{3+\deg d}{N}q^{\frac{N}{2}}<\#\pi(N,d,a)\leq \dfrac{q^N}{\varphi(d)N}+\dfrac{\deg d}{N}q^{\frac{N}{2}}.
\end{equation}
Finally, we have an analog of the Brun-Titchmarsh theorem (see \cite[Theorem 4.3]{Hsu-brun}) for polynomials
\begin{equation}\label{th :brun}
\pi(N,d,a)\leq 2\frac{q^N}{\varphi(d)(N-\deg d+1)}, \forall N>\deg d.
\end{equation}

\subsection{Counting sets for Drinfeld modules}
We introduce similar counting sets for Drinfeld modules.

\begin{defin}\label{def : countingsetdrinfeld}
Let $N>0$, $b,d\in A^+$, $X\in \R$. We consider the following sets and their cardinalities:
$$\begin{aligned}\pi_\phi(N,d)&:=\#\left\{\p\in \PP_N \ens \p\equiv r_{\p,\phi}\pmod{d}\right\}, \\
\pi^\phi(N,X)&:=\#\left\{\p\in \PP_N\ens \deg \q\leq x, \forall \q\in \PP(\p-r_{\p,\phi})\right\},\\
\pi_\phi(N,d,b)&:=\#\left\{\p \in \PP_N, \p\equiv r_{\p,\phi}\pmod{d}, r_{\p,\phi}\wedge b=1\right\}\\
T_\phi(N,d,b)&:=\#\left\{\p \in \PP_N, \p\equiv r_{\p,\phi}\pmod{d}, r_{\p,\phi}\wedge b>1\right\}\\.
\end{aligned}$$
\end{defin}

\begin{rem}
    In the case of the Carlitz module, we have seen that $r_{\p,\phi}=1$ for all $\p\in \PP$. Thus, 
    $$\pi_C(N,d)=\pi_C(N,d,b), \forall b\in A^+,$$
    which explains why the last two sets of Definition \ref{def : countingsetdrinfeld} do not appear in the work of Hsu \cite{Hsu-Carmichael}
\end{rem}

We will need the following theorem, whose first point is the analogue of the lower bound of the Prime number theorem for Arithmetic Progressions, and the second point an analogue of the Brun-Titchmarsh theorem for Drinfeld modules, but only in the case $d$ is square-free or having exactly one prime square dividing it.

\begin{theoreme}[Distribution of the Fitting for Drinfeld modules]\label{th : mainrepartition} Let $\phi$ be a Drinfeld $A$-module defined over $A$, and assume that $\phi$ is non-CM. Then, there exist two absolute constants $m_\phi,G_\phi\in \N_{>0}$ such that we have the following assertions.
\begin{enumerate}
\item\label{item : 1repartition} Let $d\in A^+$ be square-free such that $\deg \q>m_\phi, \forall \q\in \PP(d)$. Then for all $N>\deg d$, we have
\begin{equation}\tag{$C_0$}\pi_\phi(N,d)=\delta_d\dfrac{q^N}{N}+O_\phi\left(\#C_dq^{N/2}+\#C_d\dfrac{q^N/2}{N}G_\phi\deg d\right),\end{equation}
where $\#C_d:=\delta_d\#\GL_r(A/dA)$ and $\delta_d$ is a positive integer satisfying the following inequalities
$$\begin{aligned}\dfrac{1}{2}&<\xi<\varphi(d)\delta_d, \\ \dfrac{1}{q^{\deg d}}&\leq \delta_d\leq \dfrac{1}{\varphi(d)},
\end{aligned}$$ 
where $\xi$ is defined in the Appendix, Lemma \ref{minbounddeltaphi}.
\item\label{item : 2repartition} There is a minimal constant $C_\phi>0$ such that, for all $d\in A^+$ which is the product of a square-free polynomial and at most one prime square, and satisfying  $\deg \q>m_\phi, \forall \q\in \PP(d)$, we have
\begin{equation}\label{eq :C}\tag{$C_1$}\pi_\phi(N,d)\leq 4\dfrac{q^N}{\varphi(d)(N-\deg d+1)},  \forall N>C_\phi \deg d.\end{equation}
\item 
Let $d\in A^+$ a square-free polynomial, and $Q\in \PP$ coprime with $d$. We assume that $\deg \q>m_\phi, \forall \q\in \PP(dQ)$. Then there exists a positive integer $M_{dQ,\phi}$ such that for all $N>\deg d$, we have 

\begin{equation}\tag{$C_2$}\label{eq : C'}T_\phi(N,d,Q)=\dfrac{q^N}{N}\dfrac{M_{d,Q,\phi}}{h_d \#\operatorname{GL}_r(A/dQ A)}+O_\phi\left(M_{d,Q,\phi}q^{\frac{N}{2}}\left(1+\dfrac{G_\phi\deg(dQ)}{N}\right)\right),
\end{equation}
    where $$\dfrac{M_{d,Q,\phi}}{\#\GL_r(A/dQA)}\leq \dfrac{r}{\varphi(dQ)}\left(\dfrac{q^{2\deg Q}}{q^{2\deg Q}-1}\right)^{r-1}.
$$
\end{enumerate}
\end{theoreme}

Note that $C_\phi=1$ in the Carlitz module case by the Prime Number theorem \ref{th : arithmetic} for Arithmetic Progressions and the Brun-Titchmarsh theorem \ref{th :brun}.

We give a proof of this result in the Appendix (see Theorem \ref{th : last} of Subsection \ref{subsec : proofconjectures}).

\section{Number of Carmichael polynomials for Drinfeld modules}\label{sec : carmichael}

In this section, we assume that $\phi$ is a non-CM Drinfeld of rank $r$. We prove that in this case there exist infinitely many $\phi$-Carmichael polynomials. 

\subsection{Preliminary results}
We introduce the following set:
$$\EE_\phi:=\left\{E\in ]0,1[\ens \exists \alpha_{E,\phi}>0, N_{E,\phi}\in \N^+ \text{ s.t } \pi^\phi(N,(1-E)N)\geq \alpha_{\phi,E}\pi(N), \forall N\geq N_{E,\phi}\right\}.$$

It is then clear from the definition that if $E\in \EE_\phi$, then $]0,E]\in \EE_\phi$.
Note that with this definition, the set $\EE_\phi$ is not an open set in $]0,1[$ if $C_\phi\neq 1$ (i.e. the proof of \cite[Proposition 3.1]{Hsu-Carmichael} only holds if $C_\phi=1$). Next, we introduce the following set:
   $$\BB_\phi:=\left\{\begin{aligned}&B\in ]0,1[ \ens  \exists N_B\in \N, \\ &N\geq N_B\Rightarrow \pi_\phi(N,d)\geq \dfrac{\pi(N)}{2\varphi(d)},
   \forall d\in A^+ \text{ square-free}, \deg d\leq BN, \deg \q>m_\phi,  \forall \q\in \PP(d)\end{aligned}\right\}.$$

The following Lemma will allow us in Section \ref{sec : carmichael} to estimate the number of $\phi$-Carmichael polynomials.
\begin{lem}
We have 
$$\left]0,\dfrac{1}{2r^2}\right[\subseteq \BB_\phi.$$
\end{lem}

\begin{proof}
Let $B\in \left]0,\dfrac{1}{2r^2}\right[$. In particular, we have 
$$\gamma:=\dfrac{1}{2}-r^2B>0.$$
Let $d\in A^+$ square-free such that $\deg \q>m_\phi, \forall \q\in \PP(d)$. For $N>BN\geq \deg d>m_\phi$, by Theorem \ref{th : mainrepartition}, there exists a constant $K_\phi>0$ such that
$$\pi_\phi(N,d)\geq \delta_d\dfrac{q^N}{N}-K_\phi\Delta_{\phi,N,d},$$
where 
$$\Delta_{\phi,N,d}:=\# C_d q^{N/2}+r\#C_d\deg(d)\dfrac{q^{N/2}}{N}.$$
Hence,
$$2\varphi(d)\pi_\phi(N,d)\geq 2\varphi(d)\delta_d\dfrac{q^{N}}{N}-2K_\phi\left(\varphi(d)\Delta_{\phi,N,d}\right).$$
By Theorem \ref{th : mainrepartition}, we have 
$$\delta_d\varphi(d)>\xi>\dfrac{1}{2}.$$ Thus,  
    $$\begin{aligned} 2\varphi(d)\pi_\phi(N,d)&>\dfrac{q^N}{N}+
    (2\xi-1)\dfrac{q^N}{N}-2K_\phi\left(\varphi(d)\Delta_{N,\phi,d}\right).\end{aligned}$$
   We want to prove that there exists $N_B\in \N$ such that $(2\xi-1)\dfrac{q^N}{N}-K_\phi\left(\varphi(d)\Delta_{N,\phi,d}\right)\geq 0, \forall N\geq N_B$.
We have
$$(2\xi-1)\dfrac{q^N}{N}-K_\phi\left(\varphi(d)\Delta_{N,\phi,d}\right)=\dfrac{q^{N/2}}{N}\left((2\xi-1)q^{N/2}-2K_\phi\varphi(d)\#C_d\left(N+r\deg d\right)\right).$$ We have
$$\begin{aligned}(2\xi-1)q^{N/2}-2K_\phi\varphi(d)\#C_d\left(N+r\deg d\right)
&\geq(2\xi-1)q^{N/2}-2K_\phi q^{r^2\deg d}\left(N+r\deg d\right)\\
&\geq (2\xi-1)q^{N/2}-2K_\phi q^{r^2\deg BN}N\left(1+rB\right)\\
&=q^{r^2BN}\left((2\xi-1)q^{N\gamma}-2N(1+rB)\right),
\end{aligned}$$
and the last quantity is positive for $N$ large enough (recall that $\gamma>0$ and $(2\xi-1)>0$). That concludes the proof.

\end{proof}

Combined with the previous lemma, the next proposition ensures that the set $\EE_\phi$ is not empty, and gives an estimate of its size.
\begin{prop}\label{prop : pluspetitB} If $B\in \BB_\phi$, then we have $]0,B[\subseteq \mathcal{E}_\phi$.
\end{prop}

\begin{proof}
    Let $0<\delta<B<1$ and assume that $B\in \mathcal{B}_\phi$. The goal is to prove that there exists a real number $\alpha_{B,\delta,\phi}>0$, and an integer $N_{B,\delta,\phi}$  such that
    $$\pi^\phi(N, N- (B-\delta)N)\geq \alpha_{B,\delta,\phi}\pi(N), \forall N\geq N_{B-\delta,\phi}.$$
    For $N\geq 0$, we introduce the following notation:
    $$\begin{aligned}
    \epsilon&:=\dfrac{\delta^2}{8B},\\
    x_N&:=\dfrac{\delta N}{2}, a_N:=\floor{x_N},\\
    y_N&:=\left(\dfrac{\delta}{2}+\varepsilon\right)N, b_N:=\floor{y_N},\\
    \mathcal{P}_{a_N, b_N}&:=\left\{\p\in \mathcal{P}, x_N \leq \deg \p \leq y_N\right\},\\ 
    X_{B,\delta}(N)&:=\left\{(\p,d), \begin{aligned} &d\in A^+, (B-\delta)N\leq \deg d\leq BN, \mathcal{P}(d)\subseteq\mathcal{P}_{a_N,B_N} \\ &\p\in \mathcal{P}_N, p\equiv r_{\p,\phi} \pmod d
    \end{aligned}\right\}.
    \end{aligned}$$
We prove several intermediate results.

\begin{lem}\label{lem : 0}
    We have for $N$ large enough (depending only on $\delta$ and $B$)
    $$\#P_{a_N,b_N}\geq q^{\frac{\delta}{2}N}\dfrac{\epsilon}{\delta+2\epsilon}.$$
\end{lem}

\begin{proof}
    We have
    $$\#P_{a_N,B_N}=\sum\limits_{x_N\leq k\leq y_N} \#\PP_k.$$
    For $N$ large enough (depending only on $\delta$ and $B$), we have by the Prime Number theorem 
    $$\#\pi(k)\geq\dfrac{q^k}{2k}\geq \dfrac{q^{x_N}}{2y_N}, \forall x_N\leq k\leq y_N.$$
    We deduce that for $N$ large enough
    $$\#P_{a_N,b_N} \geq \dfrac{q^{x_N}}{2y_N}(y_N-x_N+1)\geq \dfrac{q^{x_N}}{2y_N}(y_N-x_N)=q^{\frac{\delta}{2}N}\dfrac{\epsilon}{\delta+2\epsilon}.$$
\end{proof}

\begin{lem}\label{lem : 1}
    If $(\p,d)\in X_{B,\delta}(N)$, then $\p\in \pi^\phi(N,N-(B-\delta)N)$.
\end{lem}
    \begin{proof}
        Let $\q\in \mathcal{P}(\p-r_{\p,\phi})$. We need to prove that $\deg \q<N-(B-\delta)N$.
        \begin{itemize} \item Case $1$: Assume that $\q\vert d$. Then
        $$\deg\q\leq (\delta/2+\epsilon)N<N-(B-\delta)N,$$
        the last inequality coming from
        $$1-(B-\delta)-(\delta/2+\epsilon)=\underbrace{1-B}_{>0}+\dfrac{\delta}{8B}\underbrace{(4B-\delta)}_{>0}>0.$$
        \item Case 2: Assume that  $\q\nmid d$. Then $d\q\vert (\p-r_{\p,\phi})$, so
        $$\deg \q\leq N-\deg d\leq N-(B-\delta)N.$$
        \end{itemize}
    \end{proof}

    \begin{lem}\label{lem : 2}
        We have
        $$\# \left\{ (\p',d')\in X_{B,\delta}(N), \p'=\p \text{ is fixed}\right\} \leq 2^{2/\delta}. $$
    \end{lem}

    \begin{proof}
        Denote by 
        $$\p-r_{\p,\phi}=\q_1^{e_1}\ldots \q_s^{e_s}$$ the prime factorization of $\p-r_{\p,\phi}$, with $ \deg \q_i\geq \dfrac{\delta}{2}N, \forall i=1,\ldots,s$. In particular, we have
        $$N=\deg \p-r_{\p,\phi}=\sum\limits_{i=1}^{s}e_i \deg\q_i\geq \dfrac{\delta}{2}N\sum\limits_{i=1}^{s}e_i.$$
        This gives $ \sum\limits_{i=1}^{s}e_i\leq \dfrac{2}{\delta}$. We deduce
        $$\begin{aligned}\# \left\{ (\p',d')\in X_{B,\delta}(N), \p'=\p \text{ is fixed}\right\}&\leq \#\left\{ d\in A^+, \p\equiv r_{\p,\phi}\pmod{d},  \deg \q\geq \dfrac{\delta}{2}N, \forall \q\in \mathcal{P}(d)\right\}\\ 
        &=\prod\limits_{i=1}^{s}(e_i+1)\\
        &\leq \prod\limits_{i=1}^{s} 2^{e_i}\\
        &\leq 2^{\sum\limits_{i=1}^{s}e_i}\leq 2^{2/\delta}.
        \end{aligned}$$
    \end{proof}

    \begin{lem}\label{lem : 3}Let $S$ be a finite set real positive numbers, and  let $u$ be a positive integer such that $\#S\geq 2u$. Then we have
    $$\sum\limits_{\substack{x_1,\ldots, x_u\in S, \\ x_i\neq x_i, i\neq j}}\dfrac{1}{x_1\ldots x_u}\geq \dfrac{1}{2^u u!}\left(\sum\limits_{x\in S}\dfrac{1}{x}\right)^u.$$
    \end{lem}
    \begin{proof}
        This is an immediate consequence of the so-called Maclaurin inequality.
    \end{proof}
    Now we prove the proposition. We have by Lemmas \ref{lem : 1} and Lemma \ref{lem : 2}

    $$\sum\limits_{\substack{(B-\delta)N\leq \deg d\leq BN, \\ \mathcal{P}(d)\subseteq \mathcal{P}_{a_N,B_N}}} \pi_\phi(N,d)=\#X_{B,\delta}(N)\leq \pi^\phi(N, N-(B-\delta)N)2^{2/\delta}.$$
 We deduce
 $$\pi^\phi(N, N-(B-\delta)N)\geq \dfrac{1}{2^{2/\delta}}\sum\limits_{\substack{(B-\delta)N\leq \deg d\leq BN\\
 \mathcal{P}(d)\subseteq \mathcal{P}_{a_N,b_N}\\ d \text{ square-free}}}\pi_\phi(N,d).$$
 Now, we pick $N$ large enough such that $a_N>m_\phi$. Since $B\in\mathcal{B}_\phi$, we obtain for $N$ large enough (depending only on $\delta$ and $B$) 
    $$\pi^\phi(N, N-(B-\delta)N) \geq \dfrac{1}{2^{2/\delta}} \sum\limits_{\substack{(B-\delta)N\leq \deg d\leq BN\\
 \mathcal{P}(d)\subseteq \mathcal{P}_{a_N,b_N}\\ d \text{ square-free}}}\dfrac{\pi(N)}{2\varphi(d)}.$$
We study the sum of the right-hand side of the inequality. From the choices of $\delta$ and $\epsilon$, there exists a positive integer $u$ such that
    $$(B-\delta)N\leq u\dfrac{\delta}{2}N\leq u\left(\dfrac{\delta}{2}+\epsilon\right)N\leq BN.$$
    Note that $\dfrac{2}{\delta}(B-\delta)\leq u\leq \dfrac{2B}{\delta}$. By Lemma \ref{lem : 0}, and since $u$ is bounded independently of $N$, for all $N$ large enough we have
    $$2u\leq \#P_{a_N,b_N}.$$ 
    In particular, for any distinct $\p_1,\ldots, \p_u\in  \mathcal{P}_{a_N,b_N}$, if we set $d=\p_1\ldots \p_u$, we obtain
    $$(B-\delta)N\leq u\dfrac{\delta}{2}N\leq \deg d\leq u\left(\dfrac{\delta}{2}+\epsilon\right)N\leq BN.$$
    We deduce that for $N$ large enough,
    $$\begin{aligned}\{d=\p_1\ldots &\p_u \text{ square-free }, \PP(d)\subseteq \mathcal{P}_{a_N,b_N}\}\\
    \subseteq &\left\{d\in A^+ \text{ square-free}, (B-\delta)N\leq \deg d\leq BN, \mathcal{P}(d)\subseteq \mathcal{P}_{a_N,b_N}\right\}.\end{aligned}$$ Finally, we obtain for $N$ large enough (depending only on $B$ and $\delta$)
    $$\begin{aligned}\pi^\phi(N, N-(B-\delta)N) &\geq \dfrac{1}{2^{2/\delta}}\dfrac{\pi(N)}{2}\sum\limits_{\substack{(B-\delta)N\leq \deg d\leq BN, \\ \mathcal{P}(d)\subseteq \mathcal{P}_{a_N,b_N}\\ 
    d \text{ square-free}}}\dfrac{1}{q^{\deg d}}\\
    &\geq \dfrac{1}{2^{2/\delta}}\dfrac{\pi(N)}{2}\sum\limits_{\substack{d=\p_1\ldots \p_u\\ d\text{ square-free}\\ \p_i\in \mathcal{P}_{a_N,b_N}}}\dfrac{1}{q^{\deg d}}\\
    &\geq \pi(N) \dfrac{1}{2^{2/\delta}}\dfrac{1}{2^{u+1} u!}\left(\sum\limits_{\p\in \PP_{a_N,b_N}}\dfrac{1}{q^{\deg \p}}\right)^u \text{ by Lemma \ref{lem : 3}}. \\
    \end{aligned}$$
    Since $\dfrac{2}{\delta}(B-\delta)\leq u\leq \dfrac{2B}{\delta}$, we need to bound $\sum\limits_{\p\in \PP_{a_N,b_N}}\dfrac{1}{q^{\deg \p}}$. We have for $N$ large enough
$$\begin{aligned}\sum\limits_{\p\in \PP_{a_N,b_N}}\dfrac{1}{q^{\deg \p}}&\geq \sum\limits_{x_N\leq k \leq y_N} \sum\limits_{\p \in \PP_k}\dfrac{1}{q^k}\\
&\geq \sum\limits_{x_N\leq k \leq y_N}\dfrac{1}{2k} \text{ since $\#\PP_k\geq q^k/2k$ for $k$ large enough,}\\
&\geq \dfrac{1}{2}\int\limits_{x_N+1}^{y_N} \dfrac{1}{x} dx\\
&=\dfrac{1}{2}\log\left(\dfrac{y_N}{x_N+1}\right)\\
&=\dfrac{1}{2}\log\left(\dfrac{\delta N/2+\epsilon N}{\delta N/2+1}\right)\\
&=\dfrac{1}{2}\log\left(\dfrac{1+\frac{2\epsilon}{\delta}}{1+\frac{2}{\delta N}}\right).
\end{aligned}
$$
We have proved that there exists an integer $N_\delta,B$ such that for all $N\geq N_{\delta,B}$ we have
$$\pi^\phi(N,N-(B-\delta)N)\geq\pi(N)\dfrac{1}{2^{2/\delta}}\dfrac{1}{2^{u+1}u!}\log\left(\dfrac{1+\frac{2\epsilon}{\delta}}{1+\frac{2}{\delta N}}\right)^u\geq  \pi(N)\dfrac{1}{2^{2/\delta}}\dfrac{1}{2^{u+1}u!}\log\left(\dfrac{1+\frac{2\epsilon}{\delta}}{1+\frac{2}{\delta N_{\delta,B}}}\right)^u,$$
    which concludes the proof.
\end{proof}

We finally prove the following result that will be the main ingredient of the proof of the main result of the paper.

\begin{prop}\label{prop : main}
Let $B\in \BB_\phi$ and let $N,N_1$ be two positive integers satisfying the following conditions:
\begin{enumerate}[label=(\roman*)]
\item  $N> \max\left\{\dfrac{N_B}{1-B}, \dfrac{8}{1-B},N_1\right\}$.
\item  $N_1> m_\phi$.
\end{enumerate}
Let $a_\phi>0$ satisfying
$$\dfrac{1}{4}>a_\phi\left(\dfrac{8C_\phi}{2C_\phi-1}+r\right).$$
 Finally, let $f\in A^+$ be a square-free polynomial such that all of the prime divisors of $f$ have the same degree $N_1$, and such that
 $$\sum\limits_{\p\in \PP(f)}\dfrac{1}{\varphi(\p)}\leq a_\phi(1-B).$$
   Then, if $N_1$ is large enough and $\lim\limits_{N_1\rightarrow +\infty} \dfrac{N_1}{N}=0$, there exists a monic polynomial $b\in A^+$, coprime with $f$ such that
   $$ N-\floor{BN}\leq \deg b \leq N-\dfrac{\floor{BN}}{C_\phi}$$  and 
    $$\begin{aligned}&\#\left\{d\in A^+, d\vert f, \deg d\leq \dfrac{\floor{BN}}{C_\phi}, bd=\p-r_{\p,\phi}, r_{\p,\phi}\wedge f=1, \deg \p\leq N\right\}\\ &\geq \dfrac{b_\phi}{2N}\#\left\{d\in A^+, d\vert f, \deg d\leq \dfrac{\floor{BN}}{C_\phi}\right\}, \end{aligned}$$
  where
    $$b_\phi= \dfrac{1}{4}-\dfrac{8C_\phi a_\phi}{2C_\phi -1}-ra_\phi>0.$$
\end{prop}

 \begin{proof}
We keep the notation of the proposition. Let $d\in A^+$ such that $d\vert f$ and $\deg d\leq \dfrac{\floor{BN}}{C_\phi}$. We set
$$ N_0:=N+C_\phi\deg d-\floor{BN},$$
satisfying
\begin{equation}\label{eq : condN0}\left\{\begin{aligned}&N\geq N_0\geq N(1-B), \\ &N_0>  C_\phi \deg d.\end{aligned}\right.\end{equation}
In particular, we have $N_0\geq \max\{8,N_B\}$,  and $ BN_0\geq \deg d$, $d$ is square-free and $\deg \q=N_1>m_\phi, \forall \q\in \PP(d)$. Thus,
\begin{equation}\label{eq : propmain1}\begin{aligned}\pi_\phi(N_0,d)&\geq \dfrac{\pi(N_0)}{2\varphi(d)}, \text{ since $B\in \mathcal{B}_\phi$ and $N_0\geq N_B$}, \\
&\geq\dfrac{q^{N_0}}{4N_0 \varphi(d)}\text{ since $N_0\geq 8$}.  \end{aligned}
\end{equation}
Next, let $\p\in \mathcal{P}(f)$. We have
$$C_\phi \deg (d\p)\leq C_\phi \deg d +\dfrac{N(1-B)}{2}<C_\phi \deg d+N-\floor{BN}=N_0.$$
We apply Theorem \ref{th : mainrepartition} and obtain
$$\pi_\phi(N_0,d \p)\leq \dfrac{4q^{N_0}}{\varphi(d\p)(N_0-\deg d\p +1)}.$$
Next, from the inequality 
$$\dfrac{1}{\varphi(d\p)}\leq \dfrac{2}{\varphi(d)\varphi(\p)},$$ we obtain

\begin{equation}\label{eq : propmain2}
    \pi_\phi(N_0,d \p)\leq \dfrac{8q^{N_0}}{\varphi(d)\varphi(\p)(N_0-\deg d\p +1)} \leq \dfrac{8C_\phi q^{N_0}}{\varphi(d)\varphi(\p)N(1-B)(2C_\phi-1)}.
\end{equation}

Combining inequalities \eqref{eq : propmain1} and \ref{eq : propmain2}, we obtain for $N$ as in the Proposition
\begin{equation}\label{eq : propmain3}\begin{aligned}
    \pi_\phi(N_0, d)-\sum\limits_{\p\in \mathcal{P}(f)}\pi_\phi(N_0, d\p)&\geq \dfrac{q^{N_0}}{4N \varphi(d)}-\sum\limits_{\p\in \mathcal{P}(f)} \dfrac{8C_\phi q^{N_0}}{\varphi(d)\varphi(\p)N(1-B)(2C_\phi-1)}\\
    &\geq \dfrac{q^{N-\floor{BN}+C_\phi \deg d}}{\varphi(d)N}\left(\dfrac{1}{4}-\dfrac{8C_\phi}{(1-B)(2C_\phi-1)}\sum\limits_{\p\in \mathcal{P}(f)} \dfrac{1}{\varphi(\p)}\right)\\
    &\geq  \dfrac{q^{N-\floor{BN}}}{N}\dfrac{q^{C_\phi\deg d}}{\varphi(d)}\left(\dfrac{1}{4}-\dfrac{8C_\phi}{(1-B)(2C_\phi-1)}a_\phi(1-B)\right)\\
    &\geq  \dfrac{q^{N-\floor{BN}}}{N}\dfrac{q^{C_\phi \deg d}}{\varphi(d)}\left(\dfrac{1}{4}-\dfrac{4C_\phi a_\phi}{2C_\phi-1}\right)\\
     &\geq \dfrac{q^{N-\floor{BN}}}{N} q^{(C_\phi-1)\deg d}b_\phi',
\end{aligned}\end{equation}
where $$b_\phi':=\dfrac{1}{4}-\dfrac{8C_\phi a_\phi}{2C_\phi-1}>0.$$
Now, we have
\begin{equation}\label{eq : promainp4}\begin{aligned}&\#\left\{\p\in \PP_{N_0}, d\in A^+, d\vert f, d\vert \p-r_{\p,\phi}, \dfrac{p-r_{\p,\phi}}{d}\wedge f=1, r_{\p,\phi}\wedge f=1\right\}\\
&\geq \pi_\phi(N_0, d)-\sum\limits_{\p\in \mathcal{P}(f)}\pi_\phi(N_0, d\p)-\sum\limits_{Q\vert f, Q\nmid d} \# T_\phi(N_0,d,Q).\end{aligned}\end{equation}
Thanks to Equation \eqref{eq : propmain3}, to give an upper bound to Equation \eqref{eq : promainp4}, it remains to give an upper bound to 
$$\sum\limits_{Q\vert f, Q\nmid d} \# T_\phi(N_0,d,Q).$$
By hypothesis, we can apply Conjecture \eqref{eq : C'} to $N_0,d, Q$ and we obtain 
$$T_\phi(N_0,d,Q)=\dfrac{q^{N_0}}{N_0}\dfrac{M_{\phi,d,Q}}{\#\GL_r(A/dQA)}+O_\phi(\Delta_{\phi,d,Q}),$$
where 
$$\Delta_{\phi,d,Q)}:=M_{\phi,d,Q}\left(q^{N_0/2}+\dfrac{r\deg(dQ)}{N_0}\right).$$
\begin{enumerate}
\item We study the main term of $T_\phi(N_0,d,Q)$. From the estimates of Conjecture \eqref{eq : C'}, we have
$$\sum\limits_{Q\vert d, Q\nmid d}\dfrac{M_{\phi,d,Q}}{\#\GL_r(A/dQA)}\leq\sum\limits_{Q\vert f, Q\nmid d}\dfrac{r}{\varphi(d)\varphi(Q)}\left(\dfrac{q^{2N_1}}{q^{2N_1}-1}\right)^{N_1}\leq \dfrac{r}{\varphi(d)}a_\phi(1-B)\left(1+\dfrac{1}{1-q^{-2N_1}}\right)^{r}, $$
hence,
\begin{equation}\label{eq : boundmainTphi}
\sum\limits_{Q\vert d, Q\nmid d}\dfrac{q^{N_0}}{N_0}\dfrac{M_{\phi,d,Q}}{\#\GL_r(A/dQA)}\leq \dfrac{q^{N-\floor{BN}}}{N}q^{(C_\phi-1)\deg d}ra_\phi \left(1+\dfrac{1}{1-q^{-2N_1}}\right)^{r}.
\end{equation}

\item We study the error term of $T_\phi(N_0,d,Q)$. We have

$$\begin{aligned}
  \dfrac{\Delta_{\phi,d,Q}}{\frac{q^{N_0}M_{\phi,d,Q}}{N_0\#\GL_r(A/dQA)}}&\leq \dfrac{\#\GL_r(A/dQA)}{q^{N_0/2}}\left(N_0+\dfrac{r\deg(dQ)}{q^{N_0/2}}\right)\\
  &\leq \left(N_0+\dfrac{r\deg(dQ)}{q^{N_0/2}}\right)q^{r^2\deg(dQ)-{N_0/2}}\\
  &\leq \left(N_0+\dfrac{r\deg(dQ)}{q^{N_0/2}}\right)q^{r^2(N_1+\frac{BN}{C_\phi}\deg(dQ))-{N_0/2}}\\
  &\leq \left(N_0+\dfrac{r\deg(dQ)}{q^{N_0/2}}\right)q^{N\left(r^2\frac{N_1}{N}+r^2\frac{B}{C_\phi}-\frac{1-B}{2}\right)}.
\end{aligned}
$$
We obtain 
$$\begin{aligned}\sum\limits_{\Q\vert f, Q\nmid d}\dfrac{\Delta_{\phi,d,Q}}{\frac{q^{N_0}M_{\phi,d,Q}}{N_0\#\GL_r(A/dQA)}}&\leq\sum\limits_{\Q\vert f, Q\nmid d} \left(N_0+\dfrac{r\deg(dQ)}{q^{N_0/2}}\right)q^{N\left(r^2\frac{N_1}{N}+r^2\frac{B}{C_\phi}-\frac{1-B}{2}\right)}\\
&\leq\left(N_0+\dfrac{r\deg(dQ)}{q^{N_0/2}}\right)q^{N\left(r^2\frac{N_1}{N}+r^2\frac{B}{C_\phi}-\frac{1-B}{2}\right)}\#\PP(f)\\
&\leq\dfrac{1}{N_1}\left(N_0+\dfrac{r\deg(dQ)}{q^{N_0/2}}\right)q^{N\left((r^2+1)\frac{N_1}{N}+r^2\frac{B}{C_\phi}-\frac{1-B}{2}\right)}.
\end{aligned}$$
From the choice $B<\dfrac{C_\phi}{C_\phi+2r^2}$ and if $\lim\limits_{N_1\rightarrow +\infty} \dfrac{N_1}{N}=0$, we obtain
$$\lim\limits_{N_1\rightarrow +\infty}\sum\limits_{\Q\vert f, Q\nmid d}\dfrac{\Delta_{\phi,d,Q}}{\frac{q^{N_0}M_{\phi,d,Q}}{N_0\#\GL_r(A/dQA)}}=0. $$
\end{enumerate}
Then, under the condition $\lim\limits_{N_1\rightarrow +\infty} \dfrac{N_1}{N}=0$, we finally obtain using Equation \eqref{eq : boundmainTphi}
\begin{equation}\label{eq : bornegeneraleprop}\Sum\limits_{Q\vert f, Q\nmid d} \#T_\phi(N_0,d,Q)\leq \dfrac{q^{N-\floor{BN}}}{N}q^{(C_\phi-1)\deg d}\left(ra_\phi +\epsilon_{\phi,N,D,Q}\right)\end{equation}
with $\epsilon_{\phi,N,d,Q}>0$ and
$$\lim\limits_{N_1\rightarrow +\infty}\epsilon_{\phi,N,d,Q}=0.$$

Combining Equation \ref{eq : propmain3}, Equation \eqref{eq : boundmainTphi} and Equation \eqref{eq : promainp4}, we obtain
for $N_1$ large enough

\begin{equation}\label{eq : finalemainprop}\#\left\{\p\in \PP_{N_0}, d\in A^+, d\vert f, d\vert \p-r_{\p,\phi}, \dfrac{p-r_{\p,\phi}}{d}\wedge f=1, r_{\p,\phi}\wedge f=1\right\}\geq 
\dfrac{q^{N-\floor{BN}}}{q^N}\dfrac{q^{(C_\phi-1) \deg d}}{\varphi(d)}\dfrac{b_\phi}{2}.\end{equation}

Set 
$$S:=\left\{(\p,d), d\vert f, \deg d\leq \dfrac{\floor{BN}}{C_\phi}, \p\in \mathcal{P}_{N_0}, d\vert \p-r_{\p,\phi}, \dfrac{\p-r_{\p,\phi}}{d}\wedge f=1, r_{\p,\phi}\wedge f=1\right\},$$
Each element $(\p,d)\in S$ gives a monic element $d_{\p,d}:=\dfrac{\p-r_{\p,\phi}}{d}$ satisfying 
$$d_{\p,d}\wedge f=1= r_{\p,\phi}\wedge f,$$ and
$$N-\floor{BN}\leq\deg d_{\p,d}\leq N-\dfrac{\floor{BN}}{C_\phi}.$$ Consider the set
$$D_2:=\left\{ b\in A^+, \exists (\p,d)\in S, b=d_{\p,d}\right\}$$ satisfying 
$$\#D_2\leq q^{N-\frac{\floor{BN}}{C_\phi}},$$and for all $b\in S$, denote by $n_b=\#\{(\p,d)\in S, b=d_{\p,d}\}$.
From one side, we obtain 
    $$\# S=\sum\limits_{b\in D_2} n_b\leq\#D_2 \max_{b\in D_2}\{n_b\}\leq q^{N-\frac{\floor{BN}}{C_\phi}}\max_{b\in D_2}=q^{N-\floor{BN}+(C_\phi-1)\frac{\floor{BN}}{C_\phi}}\max_{b\in D_2}\{n_b\},$$
    and from the other side for $N_1$ large enough
$$\begin{aligned}\# S&=\sum\limits_{d\in A^+, d\vert f, \deg d\leq \frac{\floor{BN}}{C_\phi}}\#\left\{\p \in P_{N_0}, d\vert \p-r_{\p,\phi}, \dfrac{p-r_{\p,\phi}}{d}\wedge f=, r_{\p,\phi}\wedge f=1\right\}\\
&\geq \sum\limits_{d\in A^+, d\vert f, \deg d\leq \frac{\floor{BN}}{C_\phi}}\dfrac{q^{N-\floor{BN}}}{N}\dfrac{b_\phi}{2} q^{(C_\phi-1)\deg d}\\
&\geq q^{(C_\phi-1)\frac{\floor{BN}}{C_\phi}} \dfrac{q^{N-\floor{BN}}}{N}\dfrac{b_\phi}{2} \#\left\{d\in A^+, d\vert f, \deg d\leq \frac{\floor{BN}}{C_\phi}\right\}.\end{aligned} $$ 
We finally obtain, by combining the previous bounds on $\# S$, for $N_1$ large enough

$$\max_{b\in D_2}\{n_b\}\geq \dfrac{b_\phi}{2N} \#\left\{d\in A^+, d\vert f, \deg d\leq \dfrac{\floor{BN}}{C_\phi}\right\},$$
and such an element $b$ satisfies
$$bd=\p-r_{\p,\phi}$$ for some $(\p,d)\in S$, so $b$ and $r_{\p,\phi}$ are coprime with $f$ and
$$N-\floor{BN}\leq \deg b\leq N-\dfrac{\floor{BN}}{C_\phi}.$$
\end{proof}

\subsection{The final result}\label{subsec : infinitude}

We just adapt the proof of \cite{Hsu-Carmichael} in this setting, which is itself an adaptation of the proof of \cite{Carmichael} from the classical setting.

The goal is to construct a polynomial $F$, admitting a lot a prime divisors such that 
\begin{enumerate}[label=(\roman*)]
    \item $\p-r_{\p,\phi}\vert F, \forall \p\in \PP(F)$,
    \item If we set $m_S:=\prod\limits_{\p\in S} \p$ for $S\subseteq \PP(F)$, then we want 
$$m_S\equiv r_{m_S,\phi}\pmod{F}$$ for a large number of set of prime polynomials $S$.
\end{enumerate}
Then any such $m_S$ satisfies
$$\p-r_{\p,\phi}\vert F\vert m_S-r_{m_S,\phi}, \forall \p \in \PP(m_S),$$
so are $\phi$-Carmichael by the Korselt criteria. Then we want to study the number of such $m_S$.\\

We denote by $\operatorname{Cmp}_{\phi}(N)$ the Number of $\phi$-Carmichael polynomials of degree $\leq N$.

We need the following two results (that can be found in \cite[Theorem 1.1 and Proposition 1.2]{Carmichael}) on combinatorial algebra. For an abelian group $G$, let $n(G)$ denote the length of the longest sequence
of (not necessarily distinct) elements of $G$ for which no nonempty sub-sequence has product the identity, and let $m(G)$ be the maximal order of an element of $G$.

\begin{prop}\label{prop : prop1abeliangroups}
We have
$$ n(G)<m(G)\left(1+\log\dfrac{\#G}{m(G)}\right).$$
\end{prop}

\begin{prop}\label{prop : prop2abeliangroups} Let $m>t>n(G)$. Then any sequence of $m$ elements of $G$ (not necessarily distinct) contains at least 
$$\dfrac{\binom{r}{m}}{\binom{r}{n(G)}}$$
distinct subsequences of length at most $t$ and at least $t-n$, whose product is the identity.
\end{prop}

    \begin{theoreme}\label{th : mainrank1} Let $B\in \mathcal{B}_\phi$ and let $\epsilon$ be such that $0<\epsilon < B<1$. Then there is a number $N_{\phi, \epsilon}$ such that for all $ N\geq N_{\phi,\epsilon}$, we have 
$$\operatorname{Cmb}_{\phi}(N)\geq q^{\frac{N}{C_\phi}(B-\epsilon)}.$$
\end{theoreme}
\begin{proof}
Let $B\in \BB_\phi$. By Proposition \ref{prop : pluspetitB}, we have $]0,B[\subseteq \EE_\phi$.
Pick any element $E\in ]0,B[$. Set $\delta=\dfrac{\epsilon}{8B-\epsilon}$ satisfying $0<\delta<1$. 
Now, consider three integers $N>N_1>n$ satisfying:
\begin{enumerate}[label=(\roman*)]\label{condition}
\item\label{item : 1} $N_1>n\geq (1-E)N_1$,
\item\label{item : 2} $\dfrac{8}{B(1-B)}N_1\leq N   \leq q^{N_1\delta}$,
\item\label{item : 3} $N_1\leq \frac{N(1-B)}{2C_\phi}$
\item\label{item : 4} $N_1> \max\{8, N_{E,\phi}, N_B,  x\dfrac{1}{B-1}, m_\phi\}$, where $x$ is any positive real number  satisfying
$$x>8\left(\dfrac{4C_\phi}{2C_\phi-1}+2r\right).$$
\end{enumerate}

The goal in the following will be to do $N_1\rightarrow +\infty$. We furthermore assume that
$$\lim\limits_{N_1\rightarrow +\infty} \dfrac{N_1}{N}=0,$$
and that $N_1$ is large enough as in Proposition \ref{prop : main}. We set
$$\begin{aligned}X&:=\left\{p\in \PP_{N_1} \ens \deg \q\leq n, \forall \q \in \PP(\p-r_{\p,\phi})\right\},\\ f&:=\prod\limits_{\p\in X}\p.\end{aligned}$$
We have
$$\begin{aligned}\frac{q^{N_1}}{N_1}&\geq\# X \\
&=\pi^\phi(N, n_1)\\
&\geq \pi^\phi(N_1,(1-E)N_1) \text{ since $n\geq (1-E)N_1$},\\
&\geq \alpha_{E,\phi}\pi(N_1) \text{ since $N_1\geq N_{E,\phi}$},\\
&\geq \alpha_{E,\phi}\dfrac{q^{N_1}}{2N_1} \text{ since $N_1\geq 8$.}
\end{aligned}
$$
We also have 
$$\sum\limits_{\p\in \PP(f)}\dfrac{1}{\varphi(\p)}=\dfrac{\#X}{q^{N_1}-1}\leq \dfrac{q^{N_1}}{q^{N_1}-1}\dfrac{1}{N_1}\leq \dfrac{2}{N_1}\leq \dfrac{2(B-1)}{x}.$$
Finally, we have for all $\p\vert f$
$$\deg \p=N_1\leq \dfrac{N(1-B)}{2C_\phi}$$
and 
$$N\geq \dfrac{ 2C_\phi N_1}{1-B}\geq \dfrac{8}{1-B}.$$
Then we can apply Proposition \ref{prop : main} to $B,N,f$. For $N_1$ large enough, there exists a polynomial $b\in A^+$, coprime with $f$ of degree satisfying 
$$N-\floor{BN}\leq \deg b\leq N-\dfrac{\floor{BN}}{C_\phi},$$ such that
$$\begin{aligned}&\#\left\{d\in A^+, d\vert f\deg d\leq \dfrac{\floor{BN}}{C_\phi}, bd=g_{\p,\phi}, \deg \p\leq N, r_{\p,\phi}\wedge f=1\right\}\\
&\geq \dfrac{1}{2N}\left(\dfrac{1}{4}-\dfrac{4C_\phi}{x(2C_\phi-1)}-\dfrac{2r}{x}\right)\#\left\{d\in A^+, d\vert f, \deg d\leq \dfrac{\floor{BN}}{C_\phi}\right\}\\
&\geq  \dfrac{1}{16N}\#\left\{d\in A^+, d\vert f, \deg d\leq \dfrac{\floor{BN}}{C_\phi}\right\}.\end{aligned}$$

Set $$u:=\floor{\dfrac{BN}{N_1C_\phi}}.$$
We have for $N_1$ large enough
$$\#X\geq \alpha_{\phi,E}\dfrac{q^{N_1}}{2N_1}\geq \dfrac{\alpha_{\phi,E}}{2}\dfrac{N}{N_1}q^{N_1(1-\delta)}\geq u.$$

 In particular, if we pick $u$ distinct elements of $\PP(f)$ (which is possible since $\#\PP(f)=\#X\geq u$), and denote by $U$ their product, then we have
 $$\deg U=u N_1=\floor{\dfrac{BN}{N_1C_\phi}}N_1\leq \dfrac{\floor{BN}}{C_\phi}, $$
 hence,
 $$U\in \left\{d\in A^+, d\vert f, \deg d\leq\dfrac{\floor{BN}}{C_\phi}\right\}.$$
 We deduce that for $N_1$ large enough
$$\begin{aligned}\#\left\{d\in A^+, d\vert f, \deg d\leq\dfrac{\floor{BN}}{C_\phi}\right\}
     &\geq \#\{d=\p_1 \ldots \p_u, \p_i\in X \text{ distinct}\}\\
        &=\binom{\#X}{u}  \\
        &\geq \binom{\alpha_{E,\phi}\dfrac{q^{N_1}}{2N_1}}{u},
    \end{aligned}$$
    where, for $x\geq u>0$, we define
    $$\binom{x}{u}:=\dfrac{x(x-1)\ldots (x-u+1)}{u!},$$
    satisfying
    $$\binom{x}{u}\geq \left(\dfrac{x}{u}\right)^u.$$
    Then, for $N_1$ large enough, we have
    $$\begin{aligned}\#\left\{ d\in A^+, d\vert f, \deg d\leq \dfrac{BN}{C_\phi}\right\}
        &\geq \binom{\alpha_{E,\phi}\dfrac{q^{N_1}}{2N_1}}{u}\\
        &\geq \left(\dfrac{\alpha_{E,\phi}q^{N_1}}{2N_1 u}\right)^u\\
        &\geq \left(\dfrac{\alpha_{E,\phi}C_\phi}{2B}\dfrac{q^{N_1}}{N }\right)^u \text{ since } u\leq \dfrac{BN}{C_\phi N_1},\\
        &=\left(\dfrac{\alpha_{E,\phi}C_\phi}{2B}q^{N_1(1-\delta)} \dfrac{q^{N_1\delta}}{N}\right)^u\\
        &\geq \left(\dfrac{\alpha_{E,\phi}C_\phi}{2B}q^{N_1(1-\delta)} \right)^u.
        \end{aligned}$$
        Now, we want to prove that if we pick $N$ large enough compare to $N_1$ and still satisfiyng Condition \ref{item : 2}, we will have
        \begin{equation}\label{eq : th4}  \left(\dfrac{\alpha_{E,\phi}C_\phi}{2B}q^{N_1(1-\delta)} \right)^u \geq q^{\frac{N}{C_\phi}(B-\epsilon/4)}, \text{ for $N_1$ large enough.}\end{equation}
        We have
        $$\begin{aligned}
           \dfrac{1}{N} \log_q \left(\dfrac{\alpha_{E,\phi}C_\phi}{2B}q^{N_1(1-\delta)} \right)^u&=\dfrac{u}{N}\log_q \left(\dfrac{\alpha_{E,\phi}}{2B}q^{N_1(1-\delta)} \right)\\
&=u(1-\delta)\dfrac{N_1}{N}+\dfrac{u}{N}\log_q\left(\dfrac{\alpha_{\phi,E}C_\phi}{2B}\right)\\
&\geq \dfrac{B(1-\delta)}{C_\phi}-(1-\delta)\dfrac{N_1}{N}+\dfrac{u}{N}\log_q\left(\dfrac{\alpha_{\phi,E}C_\phi}{2B}\right).
        \end{aligned}$$
Now, we have
$$\lim\limits_{N_1\rightarrow +\infty}-(1-\delta)\dfrac{N_1}{N}+\dfrac{u}{N}\log_q\left(\dfrac{\alpha_{\phi,E}C_\phi}{2B}\right)=0,$$ and 
$$\dfrac{B(1-\delta)}{C_\phi}>\dfrac{B-\dfrac{\epsilon}{4}}{C_\phi}.$$

We finally deduce that for $N_1$ large enough, we have

$$\#\left\{d\in A^+, d\vert f, \deg d\leq \dfrac{\floor{BN}}{C_\phi}, bd=g_{\p,\phi}, \deg \p\leq N, f\wedge r_{\p,\phi}=1\right\}\geq \dfrac{1}{16N}q^{\frac{N}{C_\phi}(B-\frac{\epsilon}{4})}.$$

We conclude that if we set
$$\mathcal{S}_\phi:=\left\{\p \in \PP, \deg \p\leq N, \exists d\in A^+, d\vert f, \deg d\leq \dfrac{\floor{BN}}{C_\phi}, bd=g_{\p,\phi}, f\wedge r_{\p,\phi}=1\right\},$$
then we have for $N_1$ large enough
$$\# \SSS_\phi\geq \dfrac{1}{16N}q^{\frac{N}{C_\phi}(B-\frac{\epsilon}{4})}.$$

In particular, for $N_1$ large enough, we have

\begin{equation}\label{eq : boundtheoremS}\# \SSS_\phi\geq q^{\frac{N}{C_\phi}\left(B-\frac{\epsilon}{3}\right)}
\end{equation}

 The goal now is to count the number of $S\subseteq \SSS_\phi$ such that $C_s:=\prod\limits_{\p\in S} \p$ is $\phi$-Carmichael.

 \begin{lem}
     Let $S\subseteq S_\phi$, $\#S\geq 2$, and assume that
     $$C_S\equiv r_{C_S,\phi}\pmod{f}.$$
     Then $C_S$ is $\phi$-Carmichael.
 \end{lem}
 \begin{proof}
     Let $\p\in S$. Then we have by definition of $\SSS_\phi$
     $$\p\equiv r_{\p,\phi}\pmod{b},$$
     thus, by multiplicativity of $r_{m,\phi}$, we obtain
     $$C_S\equiv r_{C_S,\phi}\pmod{b}.$$
     Moreover, since $f\wedge b=1$ and by assumption $C_S\equiv r_{C_S,\phi}\pmod{f}$, we obtain
     $$C_S\equiv r_{C_S,\phi}\pmod{bf}.$$

     For $\p\in S$, we have $\p-r_{\p,\phi}\vert bf$ by definition of $\SSS_\phi$. We conclude that
$$\p-r_{\p,\phi}\vert bf \vert C_S-r_{C_S,\phi}, \forall \p\vert C_S,$$
thus $C_S$ is $\phi$-Carmichael by the Korselt criteria.
 \end{proof}
Then, the goal is to count the number of $S\subseteq \SSS_\phi$ such that $\#S\geq 2$ and $C_S\equiv r_{C_S,\phi}\pmod{f}$. Set 
$$G:=(A/fA)^\times,$$ and $N(G), m(G)$ as in Proposition \ref{prop : prop1abeliangroups}. Since each of the elements $\p$ in $X$ have degree $N_1$, we have
        $$m(G)=q^{N_1 }-1.$$
        By Proposition \ref{prop : prop1abeliangroups}, we have
        $$\begin{aligned}n(G)&<(q^{N_1}-1)\left(1+\log\dfrac{(q^{N_1}-1)^{\# X}}{q^{N_1}-1}\right)\\
        &=(q^{N_1}-1)\left(1+(\# X-1)\log\left({q^{N_1}-1}\right)\right)\\
        &<(q^{N_1}-1)\left(1+\left(\dfrac{q^{N_1}}{N_1}-1\right)\log\left({q^{N_1}-1}\right)\right).\end{aligned}$$
        So we have for $N_1$ large enough
        \begin{equation}\label{eq : th6}n(G)< q^{2N_1} \log(q) \text{ for $N_1$ large enough}.\end{equation}
Next, for $N_1$ large enough, we have
$$\begin{aligned}&\# \SSS_\phi\geq q^{\frac{N}{C_\phi}\left(B-\frac{\epsilon}{3}\right)}\text{ by Equation \eqref{eq : boundtheoremS}},\\
&>q^{4N_1} N_1\\ 
&\geq q^{2N_1}\log(q)\\
&>n(G) \text{ by Equation \eqref{eq : th6}}.
\end{aligned}
$$
We consider an integer $t$ such that
$$\# \SSS_\phi>q^{4N_1}N_1>t>q^{2N_1}N_1>n(G),$$
which is possible from the previous inequalities for $N_1$ large enough. Fix an order
$$\SSS_\phi=\{\p_1,\ldots, \p_m\},$$
and consider the set
$$\SSS_{\phi,f}:=\left\{\p_1r_{\p_1,\phi}^{-1}\pmod{f},\ldots, \p_mr_{\p_m,\phi}^{-1}\pmod{f}\right\}\subseteq G,$$
which is well defined since for all $\p\in \SSS_\phi$, we have
$$r_{\p,\phi}\wedge f=1=\p\wedge f,$$
the last equality coming from
$$\deg \p\geq N-\floor{BN}>N_1.$$

\begin{lem}
    For $N_1$ large enough, we have $$\# \SSS_{\phi,f}=\# \SSS_{\phi}.$$
\end{lem}
\begin{proof} Let $\p,\q\in \SSS_\phi$ be distinct. We want to prove that if $N_1$ is large enough, we have
$$\p r_{\p,\phi}^{-1}\pmod{f}\not\equiv \q r_{\q,\phi}^{-1}\pmod{f},$$ which is equivalent to
$$\p r_{\q,\phi}\pmod{f}\not\equiv \q r_{\p,\phi}\pmod{f}.$$
We have for $N_1$ large enough:
$$\deg f=N_1.\#X\geq \alpha_{\phi,E}q^{N_1}>2N+1, $$
and 
$$\deg \p r_{\q,\phi}\leq 2N+1, \forall \p,\q\in \SSS_\phi.$$
We deduce that
$$\p r_{\q,\phi}\pmod{f}=\equiv \q r_{\p,\phi}\pmod{f}$$ if and only if
$$\p r_{\q,\phi}=\q r_{\p,\phi},$$
that gives $\p \vert r_{\p,\phi}$, which is impossible since $r_{\p,\phi}\neq 0$ and $\deg p>\deg r_{\p,\phi}$.
\end{proof}

We apply Proposition \ref{prop : prop2abeliangroups}. We obtain that for $N_1$ large enough, the number of $\phi$-Carmichael polynomials of the form $C_S$, $2\leq t-n(G)\leq \#S\leq t$, is at least
$$\begin{aligned}\dfrac{\binom{\#\mathfrak{P}}{t}}{\binom{\#\mathfrak{P}}{n(G)}}&\geq\dfrac{\left(\dfrac{\# \mathfrak{P}}{t}\right)^t}{\#\mathfrak{P}^{n(G)}}\\
 &= \#\mathfrak{B}^{t-n(G)}\dfrac{1}{t^t}\\
 &\geq q^{\frac{N}{C_\phi}(t-n(G)\left(B-\frac{\epsilon}{3}\right)}\dfrac{1}{t^t} \text{ by Equation \eqref{eq : boundtheoremS}.}\end{aligned} $$
 We prove that the last quantity is $\geq q^{\frac{N}{C_\phi}t\left(B-\frac{\epsilon}{2}\right)}$ for $N_1$ large enough. Applying the base $q$-logarithm, we want to prove that for $N_1$ large enough, we have
 $$\begin{aligned} &\dfrac{N}{C_\phi}(t-n(G))\left(B-\frac{\epsilon}{3}\right)\geq t\log_q(t) +\dfrac{N}{c\phi}t\left(B-\frac{\epsilon}{2}\right)\\ 
 \Leftrightarrow &\dfrac{\epsilon}{6C_\phi} \geq \dfrac{n(G)}{t}\dfrac{1}{C_\phi}\left(B-\frac{\epsilon}{3}\right)+\dfrac{\log_q(t)}{N}.
 \end{aligned}$$
 But we have
 $$\begin{aligned}
      \dfrac{n(G)}{t}\dfrac{1}{C_\phi}\left(B-\frac{\epsilon}{3}\right)+\dfrac{\log_q(t)}{N}&\leq \dfrac{q^{2N_1}\log{q}}{q^{2 N_1}N_1}\dfrac{1}{C_\phi}\left(B-\frac{\epsilon}{3}\right)+\dfrac{\log_q(t)}{N} \text{ by Equation \eqref{eq : th6}},\\
      &\leq \dfrac{\log{q}}{N_1}\dfrac{1}{C_\phi}\left(B-\frac{\epsilon}{3}\right)+\dfrac{\log_q(q^{4N_1}N_1)}{N} \text{ from the choice of $t$},\\
      &=\dfrac{\log{q}}{N_1}\dfrac{1}{C_\phi}\left(B-\frac{\epsilon}{3}\right)+\dfrac{4N_1+\log_q(N_1)}{N} 
 \end{aligned}$$
 that tend to $0$ when $N_1$ tends to $+\infty$, which proves the desired inequality.
 We have proved that for $N_1$ large enough, the number of $\phi$-Carmichael polynomials of the form $C_s$, with $2\leq t-n(G)\leq \# S\leq t$ is at least
 $$q^{\frac{N}{C_\phi}t\left(B-\frac{\epsilon}{2}\right)}.$$
 Such a $C_S$ satisfies
 $$\deg C_s\leq N.\#S\leq Nt,$$
 thus for $N_1$ large enough we proved
 \begin{equation}\label{eq : boundNT}\operatorname{Cmp}_a(Nt)\geq q^{\frac{N}{C_\phi}t\left(B-\frac{\epsilon}{2}\right)} \text{ for $N_1$ large enough.}\end{equation}
We need the following lemma to conclude.
\begin{lem}\label{lem ;finallemma}
    
For any large value of $Y\in \N$, one can find three integers $N,N_1,t$ satisfying the following conditions:
$$\left\{\begin{aligned}
&(t-1)(N-1)\leq Y\leq Nt, \\
&q^{2N_1}N_1<t<q^{4N_1}N_1, \\
&\dfrac{8N_1}{B(1-B)}<N<q^{\delta N_1},\\
& \lim\limits_{N_1\rightarrow +\infty} \dfrac{N_1}{N}=0.\end{aligned}\right.$$
\end{lem}
\begin{proof}
Given $I=\{n_1,n_1+1,\ldots, n_1+m\}\subseteq \N$, we denote by $I_{min}:=n_1$ and $I_{\max}:=n_1+m$. To simplify the notation, we denote by $k:= N_1$. For $k\in \N$, we say that a couple $(N,t)\in \N^2$ satisfies $(H_k)$ if 
\begin{equation}\tag{$H_k$}
\left\{\begin{aligned}
&k^2\leq N<\floor{q^{k\delta}} , \\ 
&kq^{2k}<t<kq^{4k}.
\end{aligned}\right.
\end{equation}
Then to prove the Lemma, it is enough to prove that for all integer $Y$ large enough, one can find $k\in \N$ and $(N,t)$ satisfying $(H_k)$ such that 
$$(t-1)(N-1)\leq Y \leq tN.$$
Fix $k$ a positive integer and $(N,t)$ satisfying $(H_k)$. Set

$$I_{N,t}:=\llbracket(N-1)(t-1),Nt \rrbracket.$$
If we fix $N$, then  we have 
$$(I_{N,t})_{\max}=Nt\geq (N-1)t=(I_{N,t+1})_{\min}.$$ We deduce that
$$\bigcup\limits_{kq^{2k}<t<kq^{4k}}I_{N,t}=\llbracket (I_{N,kq^{2k}+1})_{\min}, (I_{N,kq^{4k}-1})_{\max}\rrbracket=\llbracket (N-1)kq^{2k},N(kq^{4k}-1)\rrbracket=:J_{N,k}.$$
Next, for $k$ large enough, it is clear that we have
$$(J_{N,k})_{\max}\geq (J_{N+1,k})_{\min}.$$
We deduce that for $k$ large enough, we have
$$\bigcup\limits_{k^2\leq N<\floor{q^{k\delta}}} J_N=\left\llbracket (J_{k^2,k})_{\min}, (J_{\floor{q^{k\delta}}-1,k})_{\max}\right\rrbracket=\left\llbracket(k^2-1)kq^{2k},\left(\floor{q^{k\delta}}-1\right)(kq^{4k}-1) \right\rrbracket=: A_k.$$
Finally, it is clear that $(A_k)_{\max}\geq (A_{k+1})_{\min}$ for $k$ large enough.

We deduce that there exists a fixed positive integer $k_0$ such that
$$\bigcup\limits_{k>0} A_k\supseteq \Z_{\geq k_0}.$$
That concludes the proof.
\end{proof}

Now, we conclude the proof of Theorem \ref{th : mainrank1}.
Let $Y, N, t, N_1$ as in Lemma \ref{lem ;finallemma}, and pick $Y$ large enough so that $N_1$ is large enough so that we can apply Inequality \eqref{eq : boundNT} to $(N-1, t-1)$, and such that 
$$\left(B-\dfrac{\epsilon}{2}\right)(N-1)(t-1)\geq (B-\epsilon)Nt.$$ Then we have
$$\begin{aligned}\operatorname{Cmp}_a(Y)&\geq \operatorname{Cmp}_a((N-1)(t-1)) \text{ since $Y\geq(N-1)(t-1) $,}\\
&\geq q^{\frac{N-1}{C_\phi}(t-1)\left(B-\frac{\epsilon}{2}\right)}\text{ by Equation \eqref{eq : boundNT}},\\
&\geq q^{(B-\epsilon)\frac{N}{C_\phi}t}\\
&\geq q^{\frac{Y}{C_\phi}(B-\epsilon)}.
\end{aligned}$$
\end{proof}

In particular, since $]0,1/2r^2[\subseteq B_\phi$ we obtain the following result.

\begin{cor}\label{cor:final} Let $0<\epsilon<\dfrac{1}{2r^2}$. For all $N$ large enough, we have
$$\operatorname{Cmp}_\phi(N)\geq q^{\frac{N}{C_\phi}\epsilon}.$$
In particular, there exist infinitely many $\phi$-Carmichael polynomials.\end{cor}

\begin{rem}
    In the Carlitz module case, since $C_\phi=1=r$, we obtain
    for all $N$ large enough
    $$\operatorname{Cmp}_C(N)\geq q^{N\epsilon}$$
    for all $0<\epsilon<\dfrac{1}{2}$, which is exactly the result of \cite[Corollary 4.4)]{Hsu-Carmichael}.
\end{rem}

\section{Extension}\label{sec : generalization}
In this section, we extend the notion of Carmichael polynomial for Drinfeld modules in three different settings.

\subsection{Carmichael polynomials for the z-deformation of Drinfeld modules}

The notion of $z$-deformation of Drinfeld modules has been introduced by Anglès-Tavares Ribeiro in 2017 \cite{units}, to define more general $L$-series $L(\phi,A,z)$ of Drinfeld modules. We study the notion of Carmichael polynomials for $z$-deformation of Drinfeld modules.

Let $z$ be a new variable such that $\tau z=z\tau$. Denote by $\widetilde{A}=\F_q(z)\otimes_{\F_q} A$. The notion of monic polynomial naturally extends to $\widetilde{A}$, as well as the notion of degree in the variable $\theta$.

\begin{defin}\label{defi : zdeformation}
    The $z$-deformation of $\phi$, denoted by $\widetilde{\phi}$, is the $\F_q(z)$-algebras homomorphism
    $\widetilde{\phi}:\widetilde{A}\rightarrow \widetilde{A}\{\tau\}$, given by
    $$\widetilde{\phi}_\theta=\theta+\sum\limits_{i=1}^r \phi_{\theta,i}z^i \tau^i.$$
\end{defin}
For any prime $\p$ of $A$, it endows $\widetilde{A}/\p\widetilde{A}$ with a new structure of $\widetilde{A}$-module induced by $\widetilde{\phi}$ and denoted by $\widetilde{\phi}(\F_\p)$. Denote by $|\widetilde{\phi}(\F_\p)|_{\widetilde{A}}\in A[z]$ the monic generator of the Fitting ideals of the $\widetilde{A}$-module $\widetilde{\phi}(\F_\p)$, which is a monic polynomial, of degree $\p$. Denote
$$\p=|\widetilde{\phi}(\F_\p)|_{\widetilde{A}}+r_{\p,\phi}(z),$$
then the Fermat litthe theorem gives 
$$\widetilde{\phi}_{\p}(x)\equiv \widetilde{\phi}_{r_{\p,\phi}(z)}(x)\pmod{\p A[z]}, \forall x\in A[z].$$
We extend the quantity $r_{\p,\phi}(z)$ to arbitrary polynomials using the $L$-series of $\widetilde{\phi}$, which is defined as the following Euler product:

$$L(\phi,A,z)=\prod\limits_{\p\in \PP} \dfrac{\p}{|\widetilde{\phi}(\F_\p)|_{\widetilde{A}}}.$$
By \cite[Remark 1]{units}, the product converges in $\widetilde{K}_\infty$ and we have
$$L(\phi,A,z)=\sum\limits_{m\in A^+}\dfrac{r_{m,\phi}(z)}{m},$$
where $r_{m,\phi}(z)=\prod\limits_{\p\vert m} r_{\p,\phi}(z)^{v_\p(m)}$.

\begin{defin}
    A non-zero and composite polynomial $m\in A$ is called $\widetilde{\phi}$-Carmichael if
    $$\widetilde{\phi}_{m}(x)\equiv \widetilde{\phi}_{r_{m,\phi}(z)}(x)\pmod{m A[z]}, \forall x\in A[z].$$
\end{defin}

The interesting fact is that a $\widetilde{\phi}$-Carmichael polynomial evaluated at $1$ is a $\phi$-Carmichael polynomial, and evaluating at an element of $\xi\in \overline{\F}_q$ gives the notion of Carmichael polynomial for the $\xi$-deformation of Drinfeld modules, where the latter notion is introduced in \cite{lucas}. In other words, a $\widetilde{\phi}$-Carmichael polynomial for $\phi$ leads to universal Carmichael polynomial for all the $\xi$-deformation of $\phi$ simultaneously.

We begin with the study of the case $r_{\p,\phi}(z)=0$ for $\p\in \PP$.

\begin{lem}\label{lem : rz}
    We have $r_{\p,\phi}(z)\in zA[z], \forall \p \in \PP$.
\end{lem}

\begin{proof}
    We have by \cite[Remark 1]{units}
    $$r_{\p,\phi}(0)=\p-\left|\widetilde{\phi}(\F_\p)\right|_{\widetilde{A}}(0)=\p-\p=0.$$
\end{proof}

\begin{prop}\label{prop : rnonzero}
If $\p\vert \phi_{\theta,i}$ for $ i=1,\ldots, r$, then $r_{\p,\phi}(z)=0$. Otherwise, denote by 
$$r_{\min}:=\max\left\{ i\in \{1,\ldots, r\}, \p\nmid \phi_{\theta,i}\right\}.$$  Then $r_{\p,\phi}(z)$, seen as a polynomial in the variable $z$, is of degree $r_{\min}\deg \p$ with leading coefficient an element of $\F_q^\ast$, given exactly by the determinant of $\phi_{\theta,r_{\min}}\tau^{r_{\min}}$ over $A/\p A$.
\end{prop}

We will need the following notation and Lemma.
For $f(z)\in A[z]$ and $k\geq 0$, denote by $c_k(f(z))\in A$ the coefficient of $z^k$ in $f(z)$, i.e.
$$f(z)=\sum\limits_{k\geq 0} c_k(f(z))z^k.$$
Let $n$ be a positive integer and $M$ a matrix in $M_n(A[z])$, and denote by $r$ the maximal $z$-degree of its coefficients. We denote by
$$M^{\operatorname{red}}\in M_{n}(A)$$ the matrix obtained from $M$ by keeping only the coefficients of $z^r$ of each of its coefficient.

\begin{lem}\label{lem : coeffzdet} With the previous notation, we have $\deg_z (\det M)\leq rn$, and
$$c_{rn}(\det M)=\det (M^{\operatorname{red}}).$$
\end{lem}
\begin{proof}
It is an immediate consequence of the Leibniz formula for the computation of the determinant.    
\end{proof}
\begin{proof}[Proof of Proposition \ref{prop : rnonzero}]
Assume first that $\p\vert\phi_{\theta,i}$ for all $i=1,\ldots, r$. Then we have
$$\widetilde{\phi}_\p\equiv \p \pmod{A[z]\{\tau\}}.$$
We immediatley deduce
$$\left|\widetilde{\phi}(\F_\p)\right|_{\widetilde{A}}=\p,$$
and $r_{\p,\phi}(z)=0$.

Now, assume that there exists an integer $i\in\{1,\ldots, r\}$ such that $\phi_{\theta,i}\wedge \p=1$.

Consider $M\in M_{\deg \p}(\F_q[z])$ the matrix of $\widetilde{\phi}_\theta$ acting on $\widetilde{A}/\p\widetilde{A}$. By definition of the Fitting ideal (see also \cite[Remark 1]{units}), we have
\begin{equation}\label{eq : formulafitting}\left|\widetilde{\phi}(\F_\p)\right|_{\widetilde{A}}=\det\left(\theta I_{\deg \p}-M\right).
\end{equation}
By definition, we note that the maximal $z$-degree of the coefficients of the matrix $M$ is exactly $r_{\min}$. Thus, $\det(M)$ is a polynomial of degree at most $r_{\min}\deg\p$. Moreover, we have the following equalities

$$\begin{aligned}c_{r_{\min}\deg \p}\left(r_{\p,\phi}(z)\right)&=c_{r_{\min}\deg \p}\left(|\widetilde{\phi}\left(\F_\p\right)|_{\widetilde{A}}\right), \text{ since $r_{\p,\phi}(z)=\p-\left|\widetilde{\phi}(\F_\p)\right|_{\widetilde{A}}$},
\\
&=c_{r_{\min}\deg \p}\left(\det\left(\theta I_{r\deg \p}-M\right)\right) \text{ by Equation \eqref{eq : formulafitting}},\\
&=c_{r_{\min}\deg \p}\left( \det (M)\right)\\
&=\det\left(M^{\operatorname{red}}\right) \text{ by Lemma \ref{lem : coeffzdet}}.
\end{aligned}$$
But $M^{\operatorname{red}}$ is exactly the matrix of the action of $\phi_{\theta,r_{\min}}\tau^{r}$ over $A/\p A$, which is an invertible matrix with coefficients in $\F_q$.
That concludes the proof.
    
\end{proof}

\begin{prop}\label{prop : carmichaelifm0}
     Let $m\in A^+$ a square-free polynomial. Assume that $r_{m,\phi}(z)=0$. Then $m$ is $\widetilde{\phi}$-Carmichael if and only if
     $$r_{\p,\phi}(z)=0, \forall \p\in \PP(m).$$
\end{prop}

\begin{proof}
    Assume first that $r_{\p,\phi}(z)=0, \forall \p \in \PP(m)$. We obtain
    $$\p=\p-r_{\p,\phi}(z)\vert m-r_{m,\phi}(z)=m, \forall \p \in \PP(m),$$
    and by the Korselt criteria, $m$ is $\widetilde{\phi}$-Carmichael.

    To prove the converse, assume that $r_{m,\phi}(z)=0$, and suppose that there exists $\p\in \PP(m)$ such that $r_{\p,\phi}(z)\neq 0$. We prove that $m$ is not $\widetilde{\phi}$-Carmichael. 

 Assume that $\mu\left(\widetilde{\phi}(\F_\p)\right)\vert m-r_{m,\phi}(z)=z$. We obtain
 $$\mu\left(\widetilde{\phi}(\F_\p)\right)\in A^+. $$
 By definition, this gives us
 $$\p-r_{\p,\phi}(z)\in A^+.$$
 By Lemma \ref{lem : rz}, it implies $r_{\p,\phi}(z)=0$, contradiction with the hypothesis.
\end{proof}

 \begin{prop}\label{prop : noncarmichaelz} Let $m$ be a square-free composite number.  Assume that $r_{m,\phi}(z)\neq 0$. Then $m$ is not $\widetilde{\phi}$-Carmichael.
 \end{prop}

\begin{proof}
    Consider $\q\in \PP(m)$ such that $\deg \q\geq \deg \p, \forall \p\in \PP(m)$. Since $r_{m,\phi}(z)\neq 0$, we have $r_{\p,\phi}(z)\neq 0, \forall \p \in \PP(m)$.
    Moreover, we know that
    $$\deg_\theta r_{\p,\phi}(z)<\deg \p \leq \deg \q, \forall \p\in \PP(m).$$
    We deduce $$v_{\q}(r_{\p,\phi}(z))=0,\forall \p\in \PP(m)$$ and finally
    $$v_{\q}(r_{m,\phi}(z))=0.$$ Combined with Lemma \ref{lem : rz}, we deduce that the Newton polygon of $m-r_{m,\phi}(z)\in K_\q[z]$ has only one edge, between the points $(0,1)$ and $(\deg_z r_{m,\phi}(z), 0)$, of slope $<0$.

    If we draw the Newton polygon of $\p-r_{\p,\phi}(z)\in K_\q[z]$, for $\p\in \PP(m)$, $\p\neq \q$, it has only one edge of slope equal to $0$. Since 
    $$\mu\left(\widetilde{\phi}(\F_\p)\right)\vert_{A[z]} \left(\p-r_{\p,\phi}(z)\right),$$
    then the Newton polygon of $\mu\left(\widetilde{\phi}(\F_\p)\right)\in K_\q[z]$ has only one edge of slope equals to $0$, thus, $\mu\left(\widetilde{\phi}(\F_\p)\right)$ does not divide $m-r_{m,\phi}(z)$ in $K_\q[z]$, so neither in $A[z]$.
\end{proof}

\begin{cor}\label{cor : finitezcarmichael} Let $m\in A^+$ Then $m$ is $\widetilde{\phi}$-Carmichael if and only $m$ divides $\phi_{\theta,i}$ for all $i=1,\ldots, r$. In particular, there are only finitely many $\widetilde{\phi}$-Carmichael polynomials. 
\end{cor}

\begin{proof}
    We have the following equivalences
    $$\begin{aligned}
        m \text{ is }\widetilde{\phi}-\text{Carmichael} &\Leftrightarrow  r_{\p,\phi}(z)=0, \forall \p\in \PP(m) \text{ by Proposition \ref{prop : carmichaelifm0} and Proposition \ref{prop : noncarmichaelz}},\\
        &\Leftrightarrow \p\vert \phi_{\theta,i} \forall i=1,\ldots, r, \forall \p\in \PP(m) \text{ by Proposition \ref{prop : rnonzero}},\\
        &\Leftrightarrow m\vert \phi_{\theta,i}, \forall i=1,\ldots, r, \text{ since $m$ is square-free}.
    \end{aligned}$$
\end{proof}

\subsection{Universal Carmichael polynomials for Drinfeld modules}\label{subsec : universal}

In this section, we want to look at the existence of polynomials that are Carmichael for many Drinfeld modules simultaneously.

\begin{prop}
      Let $m\in A^+$ be $\phi$-Carmichael. Then $m$ is $\phi$-Carmichael for infinitely many Drinfeld modules.
\end{prop}        

\begin{proof}
    Let $\q\in \PP$. We consider the Drinfeld module given by
$$\psi=\q^{-1}\phi \q.$$
Then by \cite[Lemma 3.7]{ANT}, we have for all $\p\in \PP$

$$r_{\p,\psi}=\left\{\begin{aligned} &r_{\p,\phi} \text{ if } \p\neq \q, \\
&0 \text{ otherwise if } \q=\p.
\end{aligned}\right.$$
In particular, if $\q\nmid m$, we obtain
$$r_{m,\psi}=r_{m,\phi},$$
and by the Korselt criteria, $m$ is $\psi$-Carmichael.
\end{proof}

Now, we can ask if there exists a polynomial $m\in A^+$ which is $\phi$-Carmichael for all Drinfeld modules simultaneously, called a universal Carmichael polynomial.
\begin{theoreme}\label{th :universal}
    For all $m\in A^+$, there exists a rank $1$ Drinfeld module $\phi$ such that $\phi$ is not $\phi$-Carmichael. In particular, no universal Carmichael polynomial for Drinfeld modules exists.
\end{theoreme}

The remainder of this subsection is devoted to prove Theorem \ref{th :universal}. We first study in detail the rank $1$ Drinfeld modules.

The main ingredient for the rank $1$ case is the study of the Carlitz module $C$, given by the following result, that can be found in \cite[Proposition 5.6.9]{Goss}
\begin{prop}\label{prop : congruencecarlitz} Let $\p \in \PP$. We have
    $$C_\p\equiv \tau^{\deg \p} \pmod{\p A\{\tau\}}.$$ In other words, we have
    $$C_{\p,i}\equiv 0 \pmod{\p}, \forall i=0,\ldots, \deg \p-1,$$ and
    $$C_{\p, \deg \p}=1.$$
\end{prop}
We fix $a\in A-\{0\}$ and a rank one Drinfeld module
$$\phi_\theta=\theta+a\tau.$$
Given $\p$ a prime of $A$, we denote by $\rho_a(\p)$ the unique element of $\F_q$ such that
$$a^{\dfrac{q^{\deg \p}-1}{q-1}}\equiv \rho_a(\p)\pmod{\p}.$$

\begin{prop}\label{prop : equivank1}
    For all primes $\p$ of $A$, we have
    $$|\phi(\F_\p)|=\p-\rho_a(\p).$$
\end{prop}

\begin{proof} 
    Since the rank of $\phi$ is one, one knows that $\phi(\F_\p)$ is a cyclic $A$-module. Set $\mu=a^{\frac{1}{q-1}}$ so that
    $$\phi=\mu^{-1} C \mu.$$
    In particular, if $C_\p=\sum\limits_{i=0}^{\deg \p} C_{\p,i}\tau^i,$ then we have
    $$\phi_\p=\sum\limits_{i=1}^{\deg \p} C_{\p,i}a^{\frac{q^i-1}{q-1}}\tau^i.$$
    Since $C_{\p,i}\equiv 0 \pmod{\p} $ for $i=1,\ldots, \deg \p-1$ by Proposition \ref{prop : congruencecarlitz}, and $C_{\p,\deg \p}=1$ we obtain
    \begin{equation}\label{eq : divisibilityrank1}\phi_\p\equiv \rho_a(\p)\pmod{ \p A\{\tau\}}.\end{equation}
    Finally, since the rank of $\phi$ is one, we know that $\phi(\F_\p)$ is a cyclic $A$-module, hence,  
    $$|\phi(\F_\p)|= \mu(\F_\p).$$
    By Equation \eqref{eq : divisibilityrank1}, we deduce that $|\phi(\F_\p)|$ divides  $\p-\rho_a(\p)$, and since they have the same degree and are monic, they are equal.
\end{proof}

We set
$$\rho_a(m)=\prod\limits_{\p\vert m} \rho_a(\p)^{v_\p(m)}.$$
In particular, we deduce that $m$ is $\phi$-Carmichael if and only if $m$ is square-free and
\begin{equation}\label{eq : carmichaelgeneralrank1}\p-\rho_a(\p)\vert m-\rho_a(m), \forall \p \vert m.\end{equation}

\begin{lem}\label{lem : surjectivityrank1}
    Fix $s$ distinct primes $\p_1,\ldots, \p_s\in \mathcal{P}$. Then the map
    $$\begin{aligned}\phi:A&\rightarrow \F_q^s, \\
    a&\mapsto \left(\rho_a(\p_1), \ldots, \rho_a(\p_s)\right) \end{aligned}$$
    is surjective.
\end{lem}

\begin{proof}
    Fix $\p\in \mathcal{P}$. It is clear that the map
    $$\begin{aligned}\psi_\p:A/\p &\rightarrow \F_q, \\ x&\mapsto \rho_x(\p)\end{aligned}$$
    is surjective.

    Let $(\alpha_1,\ldots, \alpha_s)\in \F_q^s$ be fixed.
    For all $i=1,\ldots, s$, consider $x_i\in A/\p_i$ such that $\rho_{x_i}(\p_i)=\alpha_i$ (which is possible from the surjectivity of $\psi_\p$).
    By the Chinese remainder theorem, we can find $a\in A$ such that 
    $$a\equiv x_i \pmod{\p_i}, \forall i=1,\ldots, s.$$ we obtain
    $$\rho_a(\p_i)=\rho_{x_i}(\p_i)=\alpha_i,\forall i=1,\ldots, s.$$
\end{proof}

Now we are able to prove Theorem \ref{th :universal}.

\begin{proof}
    By contradiction, assume that $m$ is $\phi$-Carmichael for all $\phi\in A^+$. Denote by
    $$m=\p_1\ldots \p_s.$$
    By Lemma \ref{lem : surjectivityrank1}, we can pick $a,b\in A^+$ such that
    $$\left\{\begin{aligned} &\rho_a(\p_1)=\alpha\in \F_q^\ast, \\ 
    &\rho_a(\p_j)=0, \forall j\neq 1.\end{aligned}\right.$$
 and
  $$\left\{\begin{aligned} &\rho_b(\p_1)=\alpha\in \F_q^\ast, \\ 
    &\rho_b(\p_j)\neq 0, \forall j\neq 1.\end{aligned}\right.$$
    In particular, we obtain $\rho_a(m)=0$, $\rho_b(m)\in \F_q^\ast$. By the Korselt criterion applied to $\phi_\theta=\theta+a\tau$, we obtain
    $$\p_1-\alpha\vert m,$$
    and by the Korselt criterion applied to $\phi_\theta=\theta+b\tau$, we obtain
    $$\p_1-\alpha\vert m-\rho_b(m).$$
    We deduce
    $$\p_1-\alpha\vert \rho_b(m),$$
    which is a contradiction.
\end{proof}

Now, by choosing well suited Drinfeld modules and applying the Korselt criteria, one can obtain infinitely many prime polynomials satisfying certain divisi
\begin{cor}
    Let $\alpha \in \F_q^\ast$. There exist infinitely many composite and square-free polynomials $m$ such that
    $$\p-\alpha^{\deg \p} \vert m-\alpha^{\deg m}, \forall \p \vert m.$$
\end{cor}

\begin{proof} 
Consider the Drinfeld module given by $\phi_\theta=\theta+\alpha\tau$. By Proposition \ref{prop : equivank1}, we obtain
$$r_{\p,\phi}=\alpha^{\frac{q^{\deg \p}-1}{q-1}}=\alpha^{\deg \p}, \forall \p \in \PP,$$
and all polynomial $m$ that are $\phi$-Carmichael satisfy the desired divisibility, that are infinite by Theorem \ref{th : mainrank1}.
\end{proof}

\subsection{Carmichael ideals for Drinfeld modules}\label{subsec : finiteextension}

In this section, for a Drinfeld $A$-module defined over $A$ and a finite fields extension $L/K$, we introduce the notion of $\phi$-Carmichael ideal in $\oo$, where $\oo$ is the integral closure of $A$ in $L$.

We denote by 
$$N_{L/K}: \mathcal{J}_{\oo}\rightarrow \mathcal{J}_A$$
the norm map from the fractional ideals of $\oo$ to the fractional ideals of $A$. Moreover, we still denote by $N_{L/k}(\mathfrak{m})$ the monic generator of the ideal $N_{L/k}(\mathfrak{m})$, for $\mathfrak{m}$ a non-zero ideal of $\oo$. Let $\mathfrak{P}$ be a prime ideal of $\oo$, and denote by 
$\p A=\mathfrak{P}\cap A$ the ideal of $A$ under $\mathfrak{P}$, where $\p$ is a prime polynomial of $A$, thus,
$$N_{L/K}(\mathfrak{P})=\p^{f(\mathfrak{P}\vert \p A)},$$
where $f(\mathfrak{P}\vert \mathfrak{p})=\left[\oo/\mathfrak{B}:A/\p A\right]$ is the residue degree of $\mathfrak{P}$.

We know that the polynomial $\left|\phi(\oo/\mathfrak{P})\right|_A$ is monic, of degree
$$\dim_{\F_q} \oo/\mathfrak{P}=f(\mathfrak{P}\vert \p A) \deg \p=\deg N_{L/K}(\mathfrak{P}).$$ Then we can write

\begin{equation}\label{eq : fittingextension}\left|\phi(\oo/\mathfrak{P})\right|_A=N_{L/K}(\mathfrak{P})+r_{\mathfrak{P},\phi,\oo}\end{equation}
where $r_{\mathfrak{P},\phi,\oo}\in A$ is a polynomial of degree lower than the degree of $N_{L/K}(\mathfrak{P})$.

We extend the polynomial $r_{\mathfrak{P},\phi,\oo}$ to any ideal $\mathfrak{m}$ of $\oo$ $r_{m,\phi,\oo}$ by complete multiplicativity. Again, this definition makes sense with the Taelman $L$-series associated with $\phi$, defined by

$$L(\phi,\oo,1)=\prod\limits_{\mathfrak{P}\subseteq \oo-\{0\}}\dfrac{|\oo/\mathfrak{P}|_A}{|\phi(\oo/\mathfrak{P})|_A}\in K_\infty^\ast,$$
where the product runs over the non-zero prime ideals of $\oo$. Again, the Hasse-Weil bound gives
$$v_\infty\left(\dfrac{r_{m,\phi,\oo}}{N_{L/K}(\mathfrak{m})}\right)\geq \dfrac{\deg N_{L/K}(\mathfrak{m})}{r},$$ hence, the $L$-series satisfies

$$L(\phi,\oo,1)=\sum\limits_{\mathfrak{m}\subseteq \oo-\{0\}} \dfrac{r_{\mathfrak{m},\phi,\oo}}{N_{L/K}(\mathfrak{m})},$$
where the sum runs through the non-zero ideals of $\oo$. This time, with Equation \eqref{eq : fittingextension}, Fermat's little theorem can be stated as
$$\phi_{N_{L/K}(\mathfrak{P})}(x)\equiv \phi_{r_{\mathfrak{P},\phi,\oo}}(x) \pmod{\mathfrak{P}}, \forall x\in \oo. $$

\begin{defin}
    We say that a non-zero, composite and square-free ideal $\mathfrak{m}\subseteq \oo-\{0\}\in $ is $\phi$-Carmichael in $\oo$ if 

$$\phi_{N_{L/K}(\mathfrak{m})}(x)\equiv \phi_{r_{\mathfrak{m},\phi,\oo}}(x) \pmod{ \mathfrak{m}}, \forall x\in \oo.$$    
\end{defin}

By definition, we obtain the Korselt criterion.

\begin{prop}[Korselt criterion]
A non-zero, square-free composite ideal $\mathfrak{m}\subseteq \oo$ is $\phi$-Carmichael in $\oo$ if and only if
$$\mu\left(\phi(\oo/\mathfrak{B})\right)\vert N_{L/K}(\mathfrak{m})-r_{\mathfrak{m},\phi,\oo}, \forall \mathfrak{P}\vert \mathfrak{m}.$$
In particular, if
$$N_{L/K}(\mathfrak{P})-r_{\mathfrak{P},\phi,\oo}\vert N_{L/K}(\mathfrak{m})-r_{\mathfrak{m},\phi,\oo}, \forall \mathfrak{P}\vert \mathfrak{m},$$
then $\mathfrak{m}$ is $\phi$-Carmichael.
\end{prop}

We can state the main result of this subsection.

\begin{prop}\label{prop : idealcarhicmael} If $[L:K]\geq 2$,  then there exist infinitely many $\phi$-Carmichael ideals in $\oo$.
\end{prop}

\begin{proof}
   Let $\p\in A$ which splits completely in $\oo$, denoted as
   $$\p\oo=\prod\limits_{i=1}^{[L:K]} \mathfrak{P}_i.$$
Fix $\mathfrak{B}\vert \p$, satisfying 
$$N_{L/k}(\mathfrak{P})=\p A.$$
Moreover, if we denote by $\iota$ the natural injection $\iota:A \rightarrow \oo$, then it induces the isomorphism of $\F_q$-vector spaces (since $f(\mathfrak{P}\vert\p)=1$)
$$\begin{aligned}A/\p A&\simeq \oo/\mathfrak{P}, \\
a \pmod{\p A}&\mapsto a \pmod{\mathfrak{B}}.\end{aligned},$$
 that induces an isomorphism of $A$-modules
$$\phi(A/\p A)\simeq \phi(\oo/\mathfrak{P}).$$ 
We conclude that we have an isomorphism of $A$-modules
$$\phi(A/\p A)\simeq \phi(\oo/\mathfrak{P}).$$
We deduce that
$$ \p-r_{\p,\phi}=|\phi(A/\p A)|=|\phi(\oo/\mathfrak{P})|=\p-r_{\mathfrak{P},\phi,\oo}.$$ In particular, we obtain 
$$r_{\mathfrak{B},\phi,\oo}=r_{\p,\phi}, \forall \mathfrak{P}\vert \p .$$
We conclude that for all prime $\mathfrak{P}\vert \p$, we have

$$N_{L/K}(\mathfrak{P})-r_{\mathfrak{P},\phi,\oo}=\p-r_{\p,\phi}$$ and
$$N_{L/K}(\p A)-r_{\p,\phi, \oo}=\p^{[L:K]}-r_{\p,\phi}^{[L:K]},$$ which is always divisible by $\p-r_{\p,\phi}$, and by the Korselt criteria, $\p\oo$ is $\phi$-Carmichael in $\oo$.
\end{proof}

\newpage 

\input{appendix}

\end{document}

%% file: appendix.tex
\appendix
\section{Distribution of the Fitting ideals of Drinfeld modules}
In this appendix, we prove Theorem \ref{th : mainrepartition} stated in Section \ref{sec : analytical} on the analytical behavior of $\pi_\phi(N,d)$ and related sets.

\subsection{Notation}\label{subsec : notation}
We fix $\phi$ an $A$-Drinfeld module defined over $A$ of rank $r$.
For such a Drinfeld module, we introduce the set of endomorphism of $\phi$ as follows:
$$\operatorname{End}(\phi)=\left\{u\in \overline{K}\{\tau\}\ens u\phi_\theta=\phi_\theta u\right\}.$$
We know (see \cite[Section 2]{drinfeld}) that $\operatorname{End}(\phi)$ is a free $A$-module of rank in $\{1,\ldots, r\}$.
\begin{defin}
    We say that $\phi$ has no complex multiplication (simply no-CM in the following) if
    $$\operatorname{End}(\phi)=A.$$
\end{defin}

For $d\in A^+$ we denote by $\phi[d]$ the $d$-torsion of $\phi(A)$, i.e.
$$\phi[d]:=\left\{x \in \overline{K}, \phi_d(x)=0\right\},$$
that is a free $A$-module of rank $r$. We denote by $K_d:=K(\phi[d])$. In particular, the extension $K_d/K$ is Galois. We denote by $K_d^{\operatorname{cst}}$ the constant field of $K_d$, i.e.,
$$K_d^{\operatorname{cst}}:=K_d\cap \overline{\F}_q,$$that is a finite extension of $\F_q$. We denote by $g(K_d)$ the genus of $K_d$. Finally, we consider the representation 
$$\rho_{\phi,d}:\operatorname{Gal}(K_d/K)\rightarrow \operatorname{GL}_r(A/dA).$$

In the non-CM case, as a consequence of the open-image Theorem (see \cite[Theorem 0.1]{pink}), we deduce the following result (see \cite[Corollary 9]{cyclicity} for a proof).
\begin{theoreme}\label{th : galKd}
There exists a nonzero polynomial $i_\phi\in  A$ such that for every polynomial $d\in A^+$ satisfying $d\wedge i_\phi=1$, we have
$$\operatorname{Gal}(K_d/K)\simeq \operatorname{GL}_r(A/dA).$$
\end{theoreme}

Now, we want to study the constant field of the extension $K_d/K$. We begin with the rank $1$ case.

\begin{lem}\label{lem : constantfieldrank1}
    Let $\phi:A\rightarrow A\{\tau\}$ be a rank $1$ Drinfeld module, given by $\psi_\theta=\theta+\Delta \tau$. Let $d\in A^+$ such that $d\wedge \Delta=1$. Then
    $$K(\phi[d])^{\operatorname{cst}}=\F_q.$$
\end{lem}

\begin{proof}
 Denote by $\Delta=\delta \Delta'$ with $\delta\in K^{q-1}\cap A$ and $\delta'\in A-K^{q-1}$, and consider the Drinfeld module given by 
 $$\psi_\theta=\theta+\Delta' \tau.$$
 Then we have 
 $$K(\phi[d])=K(\psi[d]).$$
 \begin{enumerate}
     \item \textbf{Case 1} : Assume that $\Delta'=1$. Then we immediately obtain for all $d\in A^+$
     $$K(\psi[d])=K(C[d]),$$
     where $C$ is the Carlitz module, and it is know that
     $$K(C[d])^{\operatorname{cst}}=\F_q.$$
     \item \textbf{Case 2} : Assume that $\Delta'\neq 1$. Denote by
     $$\Delta'=c^{k_0}\prod\limits_{i=1}^s \p_i^{k_i}$$ with
     $c\in \F_q^\ast$ is a generator, $0\leq k_0<q-1$, and $0<k_i<q-1, \forall i=1,\ldots, s$. Since $d\wedge \Delta=1$, we have $d\wedge \Delta'=1$. Following Gekeler \cite{gekelerrank1}, there exists a positive integer $k_0^\ast$ such that, if we denote by $d=\deg \Delta'$, $g_0=m\wedge k_1\wedge \ldots \wedge k_s$, $g=g_0\wedge k_0^\ast$, 
     $h_0'=\dfrac{q-1}{g_0}$ and $h=\dfrac{q-1}{g}$, then we have by \cite[Theorem 4.11]{gekelerrank1},
     $$[K(\psi[d])^{\operatorname{cst}}:\F_q]=\dfrac{q-1}{\mu'},$$
     where
     $$\mu'=\dfrac{\dfrac{h}{h_0'}(q-1)\wedge (d-1)(q-1)\wedge h k_0^\ast}{\dfrac{h}{h_0'}\wedge (d-1)}.$$
     Note that
     $$t:=\dfrac{h}{h_0'}=\dfrac{g_0}{g}\in \N.$$
     The goal is to prove that $\mu'=q-1$.
     Since $g\vert k_0^\ast$, we have
     $$hk_0^\ast=(q-1)\dfrac{k_0^\ast}{g},$$ and
     $$\mu'=(q-1)\dfrac{t\wedge (d-1)\wedge\dfrac{k_0^\ast}{g}}{t\wedge (d-1)}.$$
     Now, since $g_0\vert k_1,\ldots, k_s$, we have
     $$g_0\vert \sum\limits_{i=1}^s k_i\deg\p_i=\deg d.$$
     It follows that $t\vert g_0\vert d$, so, $t\wedge(d-1)=1$ and finally $\mu'=q-1$, that concludes the proof.
 \end{enumerate}   
\end{proof}

\begin{theoreme}\label{th : constantfield} For every polynomial $d\in A^+$ satisfying $d\wedge i_\phi \phi_{\theta,r}=1$ and $q^{\deg \q}>3, \forall \q \in \PP(d)$, we have
$$K_d^{\operatorname{cst}}=\F_q,  $$
\end{theoreme}

\begin{proof}
Let $d\in A^+$ be polynomial satisfying $q^{\deg \q}>3, \forall \q \in \PP(d)$. In that case, it is well-known that 
$$D\left(\operatorname{GL}_r(A/d A)\right)=\operatorname{SL}_r(A/d A),$$
where $D(G)$ is the derivative group of a group $G$. Next, since $d\wedge i_\phi=1$, we have by Theorem \ref{th : galKd} 
$$G_d=\operatorname{GL}_r(A/d A).$$
Since $\operatorname{SL}_r(A/dA)$ is a distinguished sub-group of $\operatorname{GL}_r(A/d A)=G_d=\operatorname{Gal}(K_d/K)$, we can consider the following tower of Galois extensions:

$$
\begin{tikzcd}[arrows=dash]
  K_d \arrow[d] \\
  K_d^{\operatorname{SL}_r(A/dA)} \arrow[d] \\
  K
\end{tikzcd}
$$
where
$$K_d^{\operatorname{SL}_r(A/dA)}:=\left\{ x\in K_d\ens \sigma x=x, \forall \sigma \in \operatorname{SL}_r(A/dA)\right\}.$$
Denote by 
$$\begin{aligned} f_d: G_d &\rightarrow \operatorname{Gal}\left(K_d^{\operatorname{cst}}/\F_q\right),\\
\sigma &\mapsto \sigma_{|_{K_d^{\operatorname{cst}}}}\end{aligned}$$
This is well-defined since $K_d^{\operatorname{cst}}$ is a finite extension of $\F_q$, so has the form $\F_{q^m}$ for some positive integer $m$, and
$$\tau^m(\sigma(x))=\sigma(\tau^m(x))=\sigma(x), \forall \sigma\in G_d, x\in K_d^{\operatorname{cst}}.$$
In particular, $\operatorname{Gal}\left(K_d^{\operatorname{cst}}/K\right)$ is an abelian group. Thus, $f_d$ is trivial on the commutators of $G_d$, i.e.
$$D(G_d)\subseteq \operatorname{Ker}(f_d),$$ hence,
$$\operatorname{SL}_r(A/ dA)\subseteq  \operatorname{Ker}(f_d).$$
It means that $\operatorname{SL}_r(A/ dA)$ acts trivially on  $K_d^{\operatorname{cst}}$. This gives an inclusion
$$K_d^{\operatorname{cst}}\subseteq K_d^{\operatorname{SL}_r(A/dA)}.$$

Denote by $\psi$ the determinant module of $\phi$, that is the Drinfeld $A$-module defined by
$$\psi_\theta=\theta+(-1)^{r-1}\phi_{\theta,r}\tau.$$
By the Weil-Pairing (see \cite[Theorem 3.7.1]{Papikian}), we have
$$K_d^{\operatorname{SL}_r(A/dA)}=K(\psi[d]).$$
By Lemma \ref{lem : constantfieldrank1}, we have
$$K(\psi[d])^{\operatorname{cst}}=\F_q \text{ for } d\wedge \phi_{\theta,r}=1,$$
 that concludes the proof.
\end{proof}

We have the following properties on the extension $K_d/K$. The first point can be deduced from \cite[Theorem 1]{tagushi}, and the second from \cite[Corollary 7 p. 248]{ga} 

\begin{prop}\label{prop : ramification}
    Let $d\in A^+$.
    \begin{enumerate}
    \item Let $\p\in \PP$. Assume that $\phi$ has good reduction at $\p$ and that $\p\wedge d=1$. Then $\p$ does not ramify in $K_d$.
    \item There exists a minimal positive constant $G_\phi$, such that for any $d\in A-\F_q$, we have
    $$g(K_d)\leq G_\phi [K_d:K] \deg d,$$
    where we recall that $g(K_d)$ is the genus of $K_d$.
    \end{enumerate}
\end{prop}

Now, we will need some estimates on cardinality of some sets of matrices. We begin with the following result.

\begin{lem}\label{minbounddeltaphi}
    We have
$$
\xi:=\prod\limits_{\q\in \PP, \deg \q>1}
\left(1-\dfrac{1}{\q^{2\deg \q}-1}\right)>\dfrac{1}{2}.
$$
\end{lem}

\begin{proof}
    It is clear that this product converges. We have
    $$\log(\xi)=\sum\limits_{n\geq 2}\sum\limits_{\q\in \PP, \deg\q=n}\log\left(1-\dfrac{1}{q^{2n}-1}\right).$$
    Combining the Prime Number Theorem \ref{th : primenumbertheorem} and the following inequality for $x<1$:
    $$-\log(1-x)\leq \dfrac{x}{1-x},$$ we obtain
    $$-\log(\xi)\leq \sum\limits_{n\geq 2}\dfrac{q^n}{n}\dfrac{\dfrac{1}{q^{2n}-1}}{1-\dfrac{1}{q^{2n}-1}}=\sum\limits_{n\geq 2}\dfrac{q^n}{n(q^{2n}-2)}$$
    Now, from the inequality
    $$q^{2n}-1\geq q^{2n}\dfrac{q-1}{q},$$ we obtain
    $$-\log(\xi)\leq \dfrac{q}{q-1}\sum\limits_{n\geq2}\dfrac{1}{nq^n}=\dfrac{q}{q-1}\left(-\log\left(1-\dfrac{1}{q}\right)-\dfrac{1}{q}\right),$$
    and finally
    $$\xi\geq e^{\frac{1}{q-1}}\left(1-\dfrac{1}{q}\right)^{\frac{q}{q-1}}=\left(e\left(1-\dfrac{1}{q}\right)\right)^{\frac{1}{q-1}}\left(1-\dfrac{1}{q}\right)=\dfrac{1}{2}.$$
\end{proof}
Finally, we will need the following notation.

\begin{defin}\label{defi : classes}
    Let $d\in A-\{0\}$. We set
$$\begin{aligned}C_r(d)&:=\left\{g\in \operatorname{GL}_r(A/dA)\ens \det\left(g-\operatorname{Id}\right)= 0\right\},\\
B_r(d)&:=\left\{g\in \operatorname{GL}_r(A/dA)\ens \det(g-\operatorname{Id})=\det(g)\right\},\\
\delta_d&:= \dfrac{\#C_r(d)}{\#\GL_r(A/dA)}\\
e_d&:= \#\GL_r(A/dA)-\#C_r(d).
\end{aligned}$$
\end{defin}
 We end this Section with the following counting lemma.

\begin{lem}\label{lem : boundclasses} Let $\q\in \PP$. Then we have the following equalities.
\begin{enumerate}
    \item\label{lembound1} 
We have
$$
    \dfrac{1}{q^{\deg \q}}\leq \dfrac{\# C_r(\q)}{\#\operatorname{GL}_r(\F_\q)}\leq \dfrac{1}{q^{\deg \q}-1};
$$

\item\label{lembound2}    We have 
    $$\dfrac{\#C_r({\q^2})}{\#\operatorname{GL}_{r}(A/\q^2 A)}\leq\left(1+\dfrac{1}{q^{\deg \q}}\right)\dfrac{1}{\varphi(\q)}. $$
    
    \item\label{lembound3}  Assume that $d$ is square-free and that $\deg \q>1, \forall \q\in \PP(d)$. We have
    $$\dfrac{1}{2}<\delta_d\varphi(d)\leq 1.$$

\item\label{lembound4} We have
$$\#B_r(\q)\leq rq^{(r^2-1)\deg \q}.$$
    
\end{enumerate}
\end{lem}

\begin{proof} 
\begin{enumerate}
    \item     We set $s:=q^{\deg \q}$ throughout this proof. For $d\in A-\{0\}$, we denote by $e_r(d):=\#\operatorname{GL}_r(A/dA)-\#C_r(d)$. Then Lemma \ref{lem : boundclasses}, \ref{lembound1} is equivalent to
$$\dfrac{s-2}{s}\leq \dfrac{e_r(\q)}{\#\operatorname{GL}_r(\F_\q)}\leq \dfrac{s-1}{s}.$$
    By \cite[Proof of Theorem 8]{morrison}, we have the exact formula
    $$\dfrac{e_r(s)}{\# \operatorname{GL}_r(\F_\q)}=1+\sum\limits_{i=1}^r(-1)^ia_i=:1+S_r,$$
    where $a_i=\dfrac{1}{(s^i-1)\ldots (s-1)}$. Thus, we want to prove that
    $$\frac{-2}{s}\leq S_r\leq \frac{-1}{s}.$$
    We have, for $i\geq 1$, $\dfrac{a_{i+1}}{{a_i}}=\dfrac{1}{s^{i+1}-1}<1$. It follows that that the sequence $(a_i)$ is a decreasing sequence that converges to $0$. It follows that the alternating sum $S_r$ satisfies
    $$-a_1+a_2-a_3\leq S_r\leq -a_1+a_2.$$ We compute both sides of the inequalities. We have
    $$-a_1+a_2+\dfrac{1}{n}=\dfrac{-s^2+s+1}{s(s-1)(s^2-1)}\leq 0,$$ and
    $$-a_1+a_2-a_3+\dfrac{2}{s}=\dfrac{s^5(s-2)+s^3+2s^2-s-2}{s(s^3-1)(s^2-1)(s-1)}\geq 0,$$
    that concludes the proof.

\item We prove the second assertion. If $r=1$ then the result is clear since $C_1(d)=\{1\}$. We assume that $r\geq 2$.
Consider the map
$$\begin{aligned} \pi:\operatorname{GL}_r(A/\q^2 A)&\rightarrow \operatorname{GL}_r(A/\q A), \\
M=(a_{i,j}\pmod \q^2)_{1\leq i,j\leq r}&\mapsto (a_{i,j}\pmod \q)_{1\leq i,j\leq r},\end{aligned}.$$
Set $M_0:=(a_{i,j})\in \GL_r(A)$. This is well-defined, since $M=M_0\pmod{\q M_r(A/\q^2 A)}$ is an invertible matrix if and only if $\det (M_0)$ is coprime with $\q^2$ if and only if $\det(M_0)$ is coprime with $\q$. Moreover, this is a surjective map, and we have
$$\pi^{-1}(M_0\pmod{\q})=\left\{M_0+\q N_0 \pmod{\q^2}, N_0\in M_r(A)\right\}. $$ We deduce
$$\#\pi^{-1}(M)=q^{r^2\deg \q}, \forall M\in \GL_r(A/\q A)$$
and
\begin{equation}\label{eq : cardinalGLq2}\#\GL_r(A/\q^2A)=q^{r^2\deg \q}\#\GL_r(A/\q A).\end{equation}
Now, for each $M\in \GL_r(A/\q A)$, we study the quantity
$$\#\left( \pi^{-1}(M)\cap C_r(\q^2)\right).$$
The key argument is the following differential formula at order $1$ of the determinant:
$$\det(M+\q N)\equiv \det M+\q\operatorname{Tr}\left(\operatorname{com}(A)^tN\right)\pmod{\q^2}, \forall M,N\in M_r(A),$$
where $\operatorname{Tr}(M)$ denotes the of a matrix $M$. We obtain for $M=M_0+N_0\q$,
\begin{equation}\label{eq : dettaylor}\det(M_0-\operatorname{Id}+\q N_0)\equiv \det(M_0-\operatorname{Id})+\q\operatorname{Tr}\left(\operatorname{com}(M_0-\operatorname{Id})^tN_0\right)\pmod{\q^2}.\end{equation}
Denote by $k_0:=\operatorname{rank}_{\F_\q}(M-\operatorname{Id})$ (where we recall that $M=M_0\pmod{\q}$). We deduce the following cases.
\begin{enumerate}
    \item If $k_0=r$, then $\det(M_0-\operatorname{Id})$ is not zero modulo $\q$, thus by Equation \eqref{eq : dettaylor} we have $\pi^{-1}(M)\notin C_r(\q^2)$.
    \item Assume that $k_0\leq r-2$. It follows that the $(r-1)$-minors of $M_0-\operatorname{Id}$ are all divisible by $\q$, so $\q\vert \operatorname{com}(M_0-\operatorname{Id})$ and by Equation \eqref{eq : dettaylor} we have $\det(M_0-\operatorname{Id}+\q N_0)\equiv \det(M_0-\operatorname{Id})\pmod{\q^2}$. Moreover, since all of the  minors of $M_0-\operatorname{Id}$ are divisible by $\q$ and $r\geq 2$, we obtain $\q^2\vert \det(M_0-\operatorname{I_d})$. Hence, we have 
    $$\pi^{-1}(M)\subseteq C_r(\q^2).$$
    \item Assume that $k_0=r-1\geq 1$ (since $r\geq 2$). In particular, the matrix $M_0-\operatorname{Id}$ is non zero. Consider the following map:
    $$f:M_r(A/\q A)\rightarrow \F_q, N_0\mapsto \operatorname{Tr}(\operatorname{com}(M_0-\operatorname{Id})^tN_0.$$
    This a nonzero linear form. It follows that $f$ is surjective and that its kernel is of dimension (over $\F_\q$) $r^2-1$. In particular, it follows that 
    $$\#\pi^{-1}(M)\cap C_r(\q^2)=q^{(r^2-1)\deg \q}.$$
\end{enumerate}
For $k=0,\ldots, r$, denote by 
$$C_{r,k}({\q}):=\left\{g\in \operatorname{GL}_r(\F_\q)\ens \operatorname{rk}_{\F_\q}(g-\operatorname{Id})=k\right\}.$$
We have proved
$$\#C_{r}(\q^2)\leq q^{(r^2-1)\deg \q}\#C_{r,r-1}(\q)+\sum\limits_{k=0}^{r-2}q^{r^2\deg \q}\#C_{r,k}(\q).$$
Now, since the sets $C_{r,k}(\q)$ are disjoint subsets of $C_r(\q)$ and 
$$\bigsqcup\limits_{k=0}^{r-1} C_{r,k}(\q)\subseteq C_r(\q),$$ we deduce
$$\#C_r({\q^2})\leq (q^{r^2\deg \q}+q^{(r^2-1)\deg \q})\#C_r({\q}).$$
Finally,
$$\begin{aligned}
\dfrac{\#C_r({\q^2})}{\#\operatorname{GL}_{r}(A/\q^2 A)}&=\dfrac{\#C_r({\q^2})}{q^{r^2\deg \q}\#\operatorname{GL}_{r}(A/\q A)} \text{ by Equation \eqref{eq : cardinalGLq2}},\\
&\leq  \dfrac{1}{q^{r^2\deg \q}}(q^{r^2\deg \q}+q^{(r^2-1)\deg \q})\dfrac{\#C_r({\q})}{\#\GL_r(\F_\q)}\\
&\leq \left(1+\dfrac{1}{q^{\deg \q}}\right)\dfrac{1}{\varphi(\q)} \text{ by \eqref{lembound1}}.
\end{aligned}$$
\item By the proof of the first point \ref{lembound1} of the Lemma, we have
$$\dfrac{\#C_r(\q)}{\#\GL_r(A/\q A)}\geq \dfrac{1}{q^{\deg \q}-1}-\dfrac{1}{(q^{\deg \q}-1)(q^{2\deg \q}-1)}=\dfrac{1}{\varphi(\q)}\left(1-\dfrac{1}{q^{2\deg \q}-1}\right).$$
Set $\delta_d:=\prod\limits_{q\vert d}\dfrac{\#C_r(\q)}{\#\GL_r(A/\q A)}.$ We deduce
$$\varphi(d)\delta_d= \prod\limits_{\q\vert d}\varphi(\q)\dfrac{\#C_r(\q)}{\#\GL_r(A/\q A)}\geq \prod\limits_{\q\vert d}\left(1-\dfrac{1}{q^{2\deg \q}-1}\right).$$
In particular, if $\deg \q>1$ for all $\q\vert d$, we obtain
$$\varphi(d)\delta_d\geq \prod\limits_{\q\vert d, \deg \q>1}\left(1-\dfrac{1}{q^{2\deg \q}-1}\right)>\prod\limits_{\q\in \PP, \deg \q>1}\left(1-\dfrac{1}{q^{2\deg \q}-1}\right)>\dfrac{1}{2}, $$
the last inequality coming from Lemma \ref{minbounddeltaphi}.
\item Set $s:=q^{\deg Q}$, $S:=\F_s$ and $n:=r^2$. Let $x_1,\ldots, x_n$ be variables, set $x=(x_1,\ldots, x_n)$, consider the matrix
$$M_x:=\begin{pmatrix} x_1 & \ldots &  \\ & & \\ & & x_{n}\end{pmatrix}\in M_r(\F_q[x_1,\ldots, x_n]),$$
and the polynomial 
$$F(x):=\det(M_x-\operatorname{Id})-\det(M_x)\in \F_q[x].$$
This polynomial is of course non-trivial, of degree $d$ at most $r$. By the Schwartz-Zippel Lemma, we obtain
$$\#\left\{s\in S^n, F(s)=0\right\}\leq d \#S^{n-1}\leq r\#S^{n-1}.$$
We deduce
\begin{equation}\label{eq : boundBQ}
\#B_Q\leq  rs^{r^2-1}.
\end{equation}
That concludes the proof.
\end{enumerate}
\end{proof}

\subsection{Reinterpretation of the Fitting ideal for primes of good reduction}

The goal of this subsection is to give another interpretation of the Fitting ideal $\phi(\F_\p)$ for $\p$ a prime of good reduction, by introducing a Frobenius $\operatorname{Frob}_\p$. In particular, this will allow us to reinterpret the condition $d\vert |\phi(\F_\p)|$ in terms of $\operatorname{Frob}_\p$ belonging to some conjugacy classes $C_d$ of $\operatorname{Gal}(K_d/K)$. The reader is invited to read \cite[Chapter 4.2]{Papikian} for more details.

Let $\p\in\PP$ be a prime such that $\phi$ has good reduction at $\p$. That is the case if $\p \nmid \phi_{\theta,r}$. Then we can reduce $\phi$ modulo $\p$, that is the Drinfeld module
$$\overline{\phi}:A\rightarrow \F_\p\{\tau\}, \theta\mapsto \sum\limits_{i=0}^r \overline{\phi_{\theta,i}}\tau^i,$$
where $\overline{\phi_{\theta,i}}:=\phi_{\theta,i}\pmod{\p}$. In particular, $\pi:=\tau^{\deg \p}\in \operatorname{End}_K(\overline{\phi})$. For any prime $\ell\neq \p$, we can consider the Tate module 
$$T_{\ell}(\overline{\phi}):= \varprojlim \phi[\ell^n], $$
that is a free $A_\ell$-module of rank $r$. Then $\pi$ induces a map $\pi_\ell \in \operatorname{End}_{A_\ell}\left(T_\ell(\overline{\phi})\right)$, and since $T_\ell(\overline{\phi})$ is a free $A_\ell$-module, we can consider the characteristic polynomial of $\pi_\ell$ over the free $A_\ell$-module
$$P_{\phi,\ell,\p}(X):=\det\left(XI_r-\pi_\ell\ens T_\ell(\overline{\phi})\right).$$ By \cite[Theorem 4.2.2, Theorem 4.2.7, Theorem 4.2.6]{Papikian}, we have the following result.

\begin{prop}\label{prop : minimalpolynomial} Assume that $\phi$ has good reduction at $\p$ and that $\ell \neq \p$.
\begin{enumerate}
    \item The polynomial $P_{\phi,\ell,\p}(X)$ does not depend on the choice of $\ell\neq \p$, denoted by $P_{\phi,\p}(X)$, and we have $P_{\phi,\p}(X)\in A[X]$.
    \item Denote by
    $$P_{\phi,\p}(X):=\sum\limits_{i=0}^{r-1}a_i X^++X^r.$$
    Then we have $\deg a_i \leq \dfrac{r-i}{r}\deg \p, \forall i=0,\ldots, r-1$ and
    $$a_0=\mu_\p \p, \text{ for some }\mu_\p\in \F_q^\ast.$$
    \item $|\phi(\F_\p)|A=P_{\phi,\p}(1)A$.
\end{enumerate}
\end{prop}

In particular, Proposition \ref{prop : minimalpolynomial} gives $\operatorname{sgn}\left(P_{\phi,\p}(1)\right)=\mu_\p$, and since $|\phi(\F_\p)|$ is a monic polynomial, we obtain
$$\left\{\begin{aligned}  P_{\phi,\p}(1)&=\mu_\p|\phi(\F_\p)|,\\ P_{\phi,\p}(0)&=\p u_\p.
\end{aligned}\right.
$$

In particular, if $d\in A^+$, $Q \in \PP$, then we obtain the following equivalences:
\begin{equation}\label{eq : polyminioet1}
\left\{\begin{aligned} d\vert |\phi(\F_\p)|&\Leftrightarrow P_{\phi,\p}(1)\equiv 0\pmod{d},\\
Q\vert r_{\p,\phi}&\Leftrightarrow P_{\phi,\p}(1)\equiv P_{\phi,\p}(0)\pmod{Q}.\end{aligned}\right.
\end{equation}

Now, assume that $\p$ is non-ramified in $K_d$. We then can consider the Frobenius $\operatorname{Frob}_\p{K_d/K}\in (\operatorname{Gal}_{K_d/K}).$ Since $\operatorname{Gal}(K_d/K)$ acts on $\phi[d]$, we can consider the representation
$$\rho_{\phi,d}:\operatorname{Gal}(K_d/K)\rightarrow \operatorname{GL}_r(A/dA),$$
denoted simply by $\rho_\phi$ in the following.

Assume that $\p\nmid d$ and that $\phi$ has good reduction at $\p$. By Proposition \ref{prop : ramification}, $\p$ is non-ramified in $K_d$, and we can consider the element
$\rho_{\phi,d}\left(\operatorname{Frob}_\p(K_d/K)\right)\in \GL_r(A/dA)$.

\begin{prop}\label{prop : egaliteclefrobeniuspolynomial} Let $d\in A^+$, $\p\in \PP$ coprime with $d$, and assume that $\phi$ has good reduction at $\p$.  Then for all $\q\vert d$, we have
    $$P_{\phi,\p}(X)=\det\left(XI_r-\rho_{\phi,d}^{\q^{v_\q(d)}}(\operatorname{Frob}_\p(K_d/K))\right)\pmod{\q^{v_\q(d)}},$$
    where we identified $\operatorname{Frob}_\p(K_d/K)$ with any of its representatives, and we denote by
$$\rho_{\phi,d}(\operatorname{Frob}_\p(K_d/K))=\left(\rho_{\phi,d}^{v_\q(d)}(\operatorname{Frob}_\p(K_d/K))\right)_{\q\vert d}\in \prod\limits_{\q\vert d}\GL_r(A/\q^{v_\q(d)}A)=\GL_r(A/dA).$$
\end{prop}

\begin{proof}
Denote $\operatorname{Frob}_\p$ instead of $\operatorname{Frob}_\p(K_d/K)$ throughout the proof. Let $\q\vert d$. We have an isomorphism $\phi[d]\simeq \overline{\phi}[d]$ given by the reduction at $\p$. Moreover, from the equality
$$\operatorname{Frob}_\p(x) \pmod{p}=\pi(x\pmod{\p}), \forall x\in \phi[d],$$ 
we deduce the following commutative diagram:
$$
\begin{tikzcd}
\phi[d] \arrow[r, "\operatorname{Frob}_\p"] \arrow[d, "\sim"] & \phi[d] \arrow[d, "\sim"] \\
\overline{\phi}[d] \arrow[r, "\pi"] & \overline{\phi}[d]
\end{tikzcd}
$$
It follows  $\rho_\phi(\operatorname{Frob}_\p)$ and $ \pi$ acting over $\overline{\phi}[d])$ are conjugate in $ \GL_r(A/dA).$
It implies that for all $\q\vert d$, the reduction modulo $\q^{v_\q(d)}$ of $\rho_\phi(\operatorname{Frob}_\p)$ and the action of $\pi$ over $\overline{\phi}[\q^{v_\q(d)}]$ are conjugated in $\GL_r(A/\q^{v_\q(d)}A)$. Finally, fix any $\q\vert d$ and consider $P_{\phi,\p}(X)$ that is equal to $P_{\phi,\p,\q}(X)$ by Proposition \ref{prop : minimalpolynomial}. We have an isomorphism
    $$T_\q(\overline{\phi})/\q^{v_\q(d)} T_\q(\overline{\phi})\simeq \overline{\phi}[\q^{v_\q(d))}],$$
    and the action of $\pi_\q$ on this quotient is exactly the action of $\pi$ on $\overline{\phi}[\q^{v_\q(d)}]$. That concludes the proof.
\end{proof}

Combining Equation \eqref{eq : polyminioet1} and Proposition \ref{prop : egaliteclefrobeniuspolynomial}, we obtain the following equivalences.

\begin{cor}\label{cor : equivalenceclasses} Let $\p\in \PP$ a prime of good reduction, $d\in A^+$ and $Q\in \PP$ satisfying $dQ\wedge \p=1$. Then
$$\left\{\begin{aligned} d\vert |\phi(\F_\p)|\Leftrightarrow \det\left(I_r-\rho_{\phi,d}^{\q^{v_\q(d)}}(\operatorname{Frob}_\p)\right)=0\pmod{\q^{v_\q(d)}},\forall \q\vert d, \\
Q\vert r_{\p,\phi}\Leftrightarrow \det\left(I_d-\rho_{\phi,Q}(\operatorname{Frob}_\p)\right)=(-1)^r \det\left(\rho_{\phi,Q}(\operatorname{Frob}_\p)\right)\pmod{Q},\end{aligned}\right.$$
where we identified $\operatorname{Frob}_\p(K_d/K)$ with any of its representative, and we denote by
$$\rho_{\phi,d}(\operatorname{Frob}_\p(K_d/K))=\left(\rho_{\phi,d}^{v_\q(d)}(\operatorname{Frob}_\p(K_d/K))\right)_{\q\vert d}\in \prod\limits_{\q\vert d}\GL_r(A/\q^{v_\q(d)}A)=\GL_r(A/dA).$$
\end{cor}

\subsection{Proof of the distribution theorem}\label{subsec : proofconjectures}

The goal will be to apply the Chebotarev density Theorem to well-chosen Galois extensions and some conjugacy classes of the Galois extension. We begin by recalling the following version of the Chebotarev density Theorem in this setting, that can be found in \cite[Theorem 9]{cojocaru}.
 
\begin{theoreme}[Chebotarev density Theorem for function fields]
 Let $L/K$ (recall that $K=\F_q(\theta)$) be a finite and geometric Galois extension of genus $g(L)$. Denote by $G=\operatorname{Gal}(L/K)$. For a prime $\p\in \PP$ non-ramified in $L$, denote by $\operatorname{Frob}_\p\subseteq G$ the Frobenius at $\p$. Let $C\subseteq G$ be a union of conjugacy classes in $G$. For a positive integer $N$ denote by 
$$ \Pi_C(N,L/K):= \{\p\in \PP_N, \p \text{ non ramified in } L, \operatorname{Frob}_\p\subseteq C\}.$$
Then we have
$$\#\Pi_C(N,L/K)=\dfrac{\#C}{\#G}\dfrac{q^N}{N}+O\left(\#Cq^{N/2}+\dfrac{\#C}{\#G}\dfrac{q^{N/2}}{N}g(L)\right),$$
where the implied $O$-constant is absolute.
\end{theoreme}

In the Drinfeld module setting, combining the Chebotarev dentity Theorem and Proposition \ref{prop : ramification}, we obtain the following result using the notation of Subsection \ref{subsec : notation}.

\begin{cor}\label{cor : chebotarevdrinfeld}Let $\phi$ be an $A$-Drinfeld module defined over $A$ of rank $r$ not CM. Let $d\in A^+$ such that $K_d/K$ is geometric. Let $\p\in \PP$ non-ramified in $K_d$. Denote by $\operatorname{Frob}_\p\subseteq G_d$ the Frobenius at $\p$. Let $C\subseteq G_d$ be a union of conjugacy classes in $G$. There exists a positive constant $G_\phi$ such that for a positive integer $N$, we have
$$\#\Pi_C(N,K_d/k)=\dfrac{\#C}{\#G_d}\dfrac{q^N}{N}+O_\phi\left(\# C q^{N/2}+G_\phi \#C \dfrac{q^{N/2}}{N}\deg(d)\right),$$
where the implied $O_\phi$ constant only depends on $\phi$.
\end{cor}

We will apply this theorem multiple times to prove Theorem \ref{th : mainrepartition}. We set
\begin{equation}
m_\phi:=\operatorname{max}_{\q\in \PP(d)}\max\left\{ \deg_{\phi_{\theta,r}}, \deg i_\phi, \log_\q(3)\right\}.\end{equation}

Throughout this Section, we set the following hypothesis on polynomials $d\in A^+$:
\begin{enumerate}[leftmargin=10ex,label=$(H)_\phi$]
\item\label{Hyp}: $d\in A^+$ and $\deg \q>m_\phi,\forall \q\in \PP(d)$.
\end{enumerate}

\begin{lem}\label{lem : degreed}
    Let $d\in A^+$ satisfying \ref{Hyp}. Then  we have the following assertions:
    $$\begin{aligned}
    &\rho_{\phi,d}:G_d\simeq \GL_r(A/\q A),\\
    &K_d^{\operatorname{cst}}=\F_q, \\
    &\p\in \PP_N \text{ is non ramified in $K_d$ for $N>\deg d$}.
    \end{aligned}$$
    In particular, the last assertion tells us that for $N>\deg d$ and all $C\subseteq G$ that is a union of conjugacy classes, we have
    $$\Pi_C(N, K_d/k)=\left\{\p \in \PP_N\ens \operatorname{Frob}_\p \subseteq C\right\}.$$
\end{lem}

\begin{proof} We combine Theorem \ref{th : galKd}, Theorem \ref{th : constantfield} and Proposition \ref{prop : ramification}.
\end{proof}
Recall that in Definition \ref{defi : classes}, we introduced for $d\in A^+$
$$C_r(d):=\left\{g\in \GL_r(A/dA)\ens \det(g-\operatorname{Id})=0\right\}.$$

\begin{defin}
    Let $d\in A^+$. We set
    $$C_{d,\phi}:=\rho_{\phi,d}^{-1}(C_r(d))=\left\{\sigma\in \operatorname{Gal}(K_d/K)\ens \det(\rho_{\phi,d}(\sigma)-\operatorname{id})=0\right\}.$$
\end{defin}

We can now compare $\pi_\phi(N,d)$ and $\Pi_{C_{d,\phi}}(N,d)$.
\begin{lem}\label{lem : traduction}
Let $d\in A^+$. 
\begin{enumerate}
    \item The set $C_r(d)$ is stable by conjugacy in $\GL_r(A/dA)$ and the set $C_{d,\phi}$ is stable by conjugacy in $\operatorname{Gal}(K_d/d)$. 
    \item Assume that $d$ satisfies \ref{Hyp}. Then for $N>\deg d$, we have
    $$\pi_\phi(N,d)=\Pi_{C_{d,\phi}}(N,K_d/K).$$
    \item Assume that $d$ satisfies \ref{Hyp}. Denote by
    $$d=\prod\limits_{i=1}^s \q_i^{e_i}.$$
    Then
    $$\dfrac{\# C_{\phi,d}}{\#\operatorname{Gal}(K_d/K)}=\delta_d=\dfrac{\#C_r(d)}{\#\GL_r(A/dA)}=\prod\limits_{i=1}^s \dfrac{\#C_r({\q_i^{e_i}})}{\#\GL_r(A/\q_i^{e_i})}.$$
\end{enumerate}
\end{lem}

\begin{proof}
   The first assertion is clear. We prove the second. Assume that $d$ satisfies \ref{Hyp}. Let $N>\deg d$ and denote by $\sigma_d\in \operatorname{Frob}_\p$ a representative of the Frobenius $\operatorname{Frob}_\p(K_d/K)$. We obtain
   $$\begin{aligned}
\pi_{C_d,\phi}\phi(N,d)&=\left\{\p\in \PP_N \ens \sigma_\p\in C_{d,\phi}\right\} \text{ by Lemma \ref{lem : degreed}},  \\
&=\left\{\p \in \PP_N\ens \rho_{\phi,d}(\sigma_\p) \in C_r(d)\right\}\text{ by Lemma \ref{lem : degreed}},\\
&=\left\{\p\in \PP_N \ens \det\left(\rho_{\phi,d}^{\q^{v_d(\q}}(\sigma_\p)-\operatorname{Id}\right)=0,  \forall \q \vert d\right\}\\
&=\left\{\p \in \PP_N\ens d\vert |\phi(\F_\p)|\right\} \text{ by Corollary \ref{cor : equivalenceclasses}},\\
&=\pi_\phi(N,d).
   \end{aligned}$$
   The last assertion is just the Chinese remainder Theorem.
\end{proof}

Now, it the case $d$ has $v_\q$-adic valuation at most $2$ for all $\q\in \PP(d)$, we are able to estimate $\#C_r(d)$ by Lemma \ref{lem : boundclasses}, so we will apply the Chebotarev density Theorem. In fact, we prove the following result.

\begin{theoreme}\label{th : last} Theorem \ref{th : mainrepartition} is true.
\end{theoreme}

\begin{proof} Let $d\in A^+$ and assume that $d$ satisfies \ref{Hyp} and $d$ has the form $d=d_1d_2^2$ where $d_1,d_2$ are square-free polynomials satisfying \ref{Hyp}, denoted by
$$d_1=\q_1\ldots\q_s, \\ d_2=\ell_1\ldots \ell_k,$$
and $d_2=1$ if $k=0$, i.e. if $d$ is itself square-free. Let $N>\deg d$. Combining Lemma \ref{lem : degreed} and Corollary \ref{cor : chebotarevdrinfeld}, we obtain
$$\#\pi_\phi(N,d)=\#\pi_{C_{d,\phi}}(N,K_d/K)=\dfrac{\#C_{d,\phi}}{\#\operatorname{Gal}(K_d/K)}\dfrac{q^N}{N}+O_\phi\left(\#C_{d,\phi}q^{N/2}+G_\phi \#C_{d,\phi}\deg(d)\dfrac{q^{N/2}}{N}\right).
$$
By Lemma \ref{lem : traduction}, we obtain
$$\dfrac{\#C_{d,\phi}}{\#\GL_r(A/dA)}=\delta_d=\delta_{d_1}\delta_{d_2}=\prod\limits_{i=1}^{s}\dfrac{\#C_r(\q_i)}{\#\GL_r(A/\q_iA)}\prod\limits_{j=1}^k \dfrac{\#C_r(\ell_j^2)}{\#\GL_r(A/\ell_j^2A)}.$$
By Lemma \ref{lem : boundclasses}, \ref{lembound1}, we have
$$\prod\limits_{i=1}^s \dfrac{1}{q^{\deg \q_i}}\leq \delta_{d_1}\leq \prod\limits_{i=1}^{s}\dfrac{1}{q^{\deg \q_i}-1},$$ i.e.
$$\dfrac{1}{q^{\deg d_1}}\leq \delta_{d_1}\leq \dfrac{1}{\varphi(d)}.$$
By Lemma \ref{lem : boundclasses}, \ref{lembound3}, we have
$$\dfrac{1}{2}<\varphi(d_1)\delta_{d_1}.$$
By Lemma \ref{lem : boundclasses}, \ref{lembound2}, we have
$$\delta_{d_2}\leq \prod\limits_{j=1}^{k}\left(1+\dfrac{1}{q^{\deg \ell_j}}\right) \dfrac{1}{q^{\deg \ell_j}-1}=\dfrac{1}{\varphi(d_2)}\prod\limits_{j=1}^{k}\left(1+\dfrac{1}{q^{\deg \ell_j}}\right).$$ 
\begin{enumerate}
    \item The first assertion of Theorem \ref{th : mainrepartition} is then true, corresponding to the case $d=d_1$.
    \item We prove the second assertion. This corresponds to the case $d$ satisfies \ref{Hyp} and $d_2=1$ or $d_2=\q$ is a prime. We want to prove that there exists a universal constant $C_\phi>0$ such that
    $$\pi_\phi(N,d)\leq 4\dfrac{q^N}{\varphi(d)(N-\deg d+1)}$$ for $d$ satisfying \ref{Hyp}. Denote by $k=0$ if $d=d_1$ is square-free, and $k=1$ if $d_2=\q$ is a prime polynomial. Denote by
    $$K:=\#C_r(d)q^{N/2}\left(1+\dfrac{G_\phi\deg d}{N}\right).$$
    We have seen that there exists a constant $K_\phi>0$ such that
    $$\pi_\phi(N,d)\leq \delta_d \dfrac{q^N}{N}+ KK_\phi.$$
    We have
    $$\dfrac{KK_\phi}{\delta_d\frac{q^N}{N}}=\dfrac{\#\GL_r(A/dA)K_\phi(N+G_\phi\deg d)}{q^{N/2}}< Nq^{r^2\deg d-\frac{N}{2}}K_\phi(1+G_\phi).$$
    If we choose $N>c_\phi \deg d$ for some constant $c_\phi$, we have
    $$\dfrac{KK_\phi}{\delta_d\frac{q^N}{N}}<1,$$ so
    $$\pi_\phi(N,d)<2\delta_d\dfrac{q^N}{N}=2\delta_{d_1}\delta_{\q}^k\dfrac{q^N}{N}\leq 2\dfrac{1}{\varphi(d)}\left(1+\dfrac{1}{q^{\deg \q}}\right)^k\dfrac{q^N}{N}\leq \dfrac{4}{\varphi(d)N}q^N\leq \dfrac{4}{\varphi(d)(N-\deg d+1)}q^N.$$
    Finally, we set 
    $$C_\phi:=\min\{c_\phi\in \N, \text{ Equation } \eqref{eq :C}\text{ is true}\}.$$
    \item We prove the last point of Theorem \ref{th : mainrepartition}.
Let $d_1,d_2\in A^+$ be coprime and satisfying \ref{Hyp}. Set $d=d_2d_2$. We deduce the following isomorphism:
$$\operatorname{Gal}(K_{d}/K)\simeq \GL_r(A/dA)\simeq \GL_r(A/d_1A)\GL_r(A/d_2A)\simeq \operatorname{Gal}(K_{d_1}/K)\times \operatorname{Gal}(K_{d_2}/K).$$
It follows that $K_{d_1}\cap K_{d_2}=K$, and the following commutative diagram:
    $$
\begin{tikzcd}[
    column sep=2cm,
    row sep=1.5cm,
    cells={nodes={scale=1.2}}
]
\operatorname{Gal}(K_{d}/K)
\arrow[r, "\rho_{\phi,d}", "\sim" swap]
\arrow[d, "f_{\phi,d}" ]
&
\GL_r(A/dA)
\arrow[d, "\mu_d", "\sim" swap]
\\
\operatorname{Gal}(K_{d_1}/K)\times \operatorname{Gal}(K_{d_2}/K)
\arrow[r, "\rho_{\phi,d_1}\times\rho_{\phi,d_2}", "\sim" swap]
&
\GL_r(A/d_1A)\times \GL_r(A/d_2A)
\end{tikzcd}
$$
where $\mu_d$ is the natural isomorphism and  $f_{\phi,d}$ is the restriction on each component, i.e.
$$f_{\phi,d}(\sigma)=\left(\sigma_{|K_{d_1}}, \sigma_{|K_{d_2}}\right), \forall \sigma\in \operatorname{Gal}(K_{d_1d_2}/K).$$
It follows that $f_{\phi, d}$ is an isomorphism. Moreover, pick $\sigma_{\p,d}$ a representative of $\operatorname{Frob}_\p(K_{d}/K)$ and consider $\sigma_{\p,d_1}\in \operatorname{Frob}_\p(K_{d_1}/K)$ (resp. $ \sigma_{\p,d_2}\in \operatorname{Frob}_\p(K_{d_2}/K)$) the restriction of $\sigma_{\p,d}$ to $K_{d_1}$ (resp. to $K_{d_2}$). We obtain
$$(\rho_{\phi,d_1}(\sigma_{\p,d_1}),\rho_{\phi,d_2}(\sigma_{\p,d_2})=\mu_d \circ \rho_{\phi,d}\left(\sigma_{\p,d}\right). $$

In particular, in the case $d=d_1$ is square free satisfying \ref{Hyp} and $d_2=Q$ satisfying \ref{Hyp}, we use the classes $B_r(Q)$ and $C_r(d)$ introduced in Definitio \ref{def : countingsetdrinfeld}. The set 
$$\mu_{dQ}^{-1}\left(C_r(d)\times B_r(Q)\right)\subseteq \GL_r(A/dQA)$$ is stable by conjugacy in $\GL_r(A/dQ)A$. Then
$$\rho_{\phi,dQ}^{-1}\circ \mu_{dQ}^{-1}\left(C_r(d)\times B_r(Q)\right)\subseteq \operatorname{Gal}(K_{dQ}/K)$$
is stable by conjugacy in $\operatorname{Gal}(K_{dQ}/K)$. Then for $N>c_\phi\deg d$, we have

$$\begin{aligned}T_\phi(N,d)&=\left\{\p\in \PP_N\ens d\vert |\phi(\F_\p)\, Q\vert r_{\p,\phi}\right\}\\
&=\left\{\p\in \PP_N,\left( \rho_{\phi,d}\left(\sigma_\p(K_d/K)\right), \rho_{\phi,Q}\left(\sigma_\p(K_Q/K)\right)\right)\in C_r(d)\times B_r(Q)\right\} \text{ by Corollary \ref{cor : equivalenceclasses}},\\
&=\left\{\p\in \PP_N, \mu_{dQ}\circ \rho_{\phi,dQ}\left(\sigma_\p(K_{dQ}/K)\right)\in C_r(d)\times B_r(Q)\right\}\\
&=\left\{\p \in \PP_N\ens \sigma_\p(K_{dQ}/K)\in \rho_{\phi,dQ}^{-1}\circ \mu_{dQ}^{-1}\left(C_r(d)\times B_r(Q)\right)\right\}\\
&=\Pi_{ \rho_{\phi,dQ}^{-1}\circ \mu_{dQ}^{-1}\left(C_r(d)\times B_r(Q)\right)}\left(N,K_d/K)\right) \text{ by Lemma \ref{lem : degreed}}.
\end{aligned}
$$

Since 
$$\#\rho_{\phi,dQ}^{-1}\circ \mu_{dQ}^{-1}\left(C_r(d)\times B_r(Q)\right)=\#C_r(d)\#B_r(Q),$$
by \ref{cor : chebotarevdrinfeld} we obtain 
$$T_\phi(N,d,Q)=\dfrac{\#C_r(d) \# B_r(Q)}{\#\GL_r(A/dQA)}\dfrac{q^N}{N}+O_\phi\left(\#C_r(d) \# B_r(Q)q^{N/2}\left(1+\dfrac{G_\phi\deg(dQ)}{N}\right)\right).$$

Finally, it remains to bound the cardinality of the classes. By Lemma \ref{lem : boundclasses}, we have

$$\begin{aligned}\dfrac{\#C_r(d)}{\# \GL_r(A/dA)}&\leq \dfrac{1}{\varphi(d)}, \\ 
\#B_r(Q)&\leq q^{(r^2-1)\deg Q}.
\end{aligned}$$

In particular, 
$$\dfrac{\#B_Q}{\#\operatorname{GL}_r(A/QA)}\leq \dfrac{rs^{r^2-1}}{\#\GL_r(A/QA)}=\dfrac{rs^{r^2-1}}{\prod\limits_{i=0}^{r-1}(s^r-s^i)}=\dfrac{r}{\varphi(Q)}\prod\limits_{i=0}^{r-2}\dfrac{s^r}{s^r-s^i}\leq \dfrac{r}{\varphi(Q)} \left(\dfrac{s^2}{s^2-1}\right)^{r-1},$$
and finally
$$
    \dfrac{\# C_{d,Q}}{\#\GL_r(A/QdA)} =\dfrac{\#C_d \# B_Q}{\#\GL_r(A/dA)  \#\GL_r(A/QA)}\leq \dfrac{1}{\varphi(d)}\dfrac{r}{\varphi(Q)}\left(\dfrac{s^2}{s^2-1}\right)^{r-1}.$$
That concludes the proof.
\end{enumerate}
\end{proof}

%% file: main.bbl
\begin{thebibliography}{99}

\bibitem[AGP]{Carmichael}
W. R. Alford, A. Granville and C. Pomerance,
\emph{There are infinitely many Carmichael numbers},
Annals of Mathematics, 139 (3), 703--722, 1994.

\bibitem[AT]{units}
B. Anglès and F. Tavares Ribeiro,
\emph{Arithmetic of function field units},
Mathematische Annalen, 367, 501--579, 2017.

\bibitem[ANT]{ANT}
B. Anglès, T. Ngo Dac and F. Tavares Ribeiro,
\emph{A class formula for admissible Anderson modules},
Inventiones Mathematicae, 229, 563--606, 2022.

\bibitem[Carl]{carlitz}
L. Carlitz,
\emph{On certain functions connected with polynomials in a Galois field},
Duke Mathematical Journal, 1 (1), 137--168, 1935.

\bibitem[Carm]{Carmichaeloriginal}
R. D. Carmichael,
\emph{Note on a new number theory function},
Bulletin of the American Mathematical Society, 16, 232--238, 1910.

\bibitem[CGL]{cgl}
X. Caruso, Q. Gazda and A. Lucas,
\emph{Wieferich primes for Drinfeld modules},
Preprint, 2024.
\url{https://arxiv.org/abs/2412.11588}.

\bibitem[C]{cojocaru}
A. C. Cojocaru,
\emph{The Erdős and Halberstam theorems for Drinfeld modules of any rank (with an appendix by Hugh Thomas)},
Acta Arithmetica, 131, 317--340, 2008.

\bibitem[D]{drinfeld}
V. G. Drinfeld,
\emph{Elliptic modules},
Mathematics of the USSR-Sbornik, 23 (4), 561--592, 1974.

\bibitem[Ga]{ga}
F. Gardeyn,
\emph{Une borne pour l'action de l'inertie sauvage sur la torsion d'un module de Drinfeld},
Archiv der Mathematik, 79 (4), 241--251, 2002.
\url{https://doi.org/10.1007/s00013-002-8310-5}.

\bibitem[Ge]{gekelerrank1}
E.-U. Gekeler,
\emph{The Galois image of twisted Carlitz modules},
Journal of Number Theory, 163, 316--330, 2016.

\bibitem[Gor]{gordon}
D. Gordon,
\emph{Pseudoprimes on elliptic curves},
in \emph{Number Theory},
De Gruyter, Berlin, 291--305, 1989.

\bibitem[Gos]{Goss}
D. Goss,
\emph{Basic Structures of Function Field Arithmetic},
Springer-Verlag, Berlin, 1996.

\bibitem[H1]{Hsu-brun}
C.-N. Hsu,
\emph{The Brun--Titchmarsh theorem in function fields},
Journal of Number Theory, 79, 67--82, 1999.

\bibitem[H2]{Hsu-Carmichael}
C.-N. Hsu,
\emph{On Carmichael polynomials},
Journal of Number Theory, 71, 257--274, 1998.

\bibitem[KT]{cyclicity}
W. Kuo and D. Tweedle,
\emph{Cyclicity of Drinfeld modules},
Bulletin of the London Mathematical Society, 53, 1500--1519, 2021.
\url{https://doi.org/10.1112/blms.12513}.

\bibitem[L]{lucas}
A. Lucas,
\emph{A $P$-adic class formula for Anderson $t$-modules},
Journal of the London Mathematical Society, 113, e70529.
\url{https://doi.org/10.1112/jlms.70529}.

\bibitem[M]{morrison}
K. E. Morrison,
\emph{Integer sequences and matrices over finite fields},
Preprint, 2006.
\url{https://arxiv.org/abs/math/0606056}.

\bibitem[MT]{murty}
V. K. Murty and J. Scherk,
\emph{Effective versions of the Chebotarev density theorem for function fields},
Comptes Rendus de l'Académie des Sciences de Paris, Série I, 319 (6), 523--528, 1994.

\bibitem[P]{Papikian}
M. Papikian,
\emph{Drinfeld Modules},
Volume 296, Cham: Springer, 2023.

\bibitem[RP]{pink}
R. Pink and E. Rütsche,
\emph{Adelic openness for Drinfeld modules in generic characteristic},
Journal of Number Theory, 129, 882--907, 2009.

\bibitem[R]{Rosen}
M. Rosen,
\emph{Number Theory in Function Fields},
Volume 210, Springer, 2002.

\bibitem[St]{bounding}
R. P. Stanley,
\emph{Enumerative Combinatorics}, Volume 1, 2nd edition,
Cambridge Studies in Advanced Mathematics, Cambridge University Press, 2011.

\bibitem[S]{Silverman}
J. H. Silverman,
\emph{Elliptic Carmichael numbers and elliptic Korselt criteria}, Preprint, 2011, \url{https://doi.org/10.48550/arXiv.1108.3830}.

\bibitem[T]{taelman}
L. Taelman,
\emph{Special $L$-values of Drinfeld modules},
Annals of Mathematics, 175, 369-391, 2012.

\bibitem[Tg]{tagushi}
Y. Taguchi,
\emph{Good reduction of elliptic modules},
Journal of the Mathematical Society of Japan, 34 (3), 475--487, 1982.
\url{https://doi.org/10.2969/jmsj/03430475}.

\bibitem[W]{wright}
T. Wright,
\emph{There are infinitely many elliptic Carmichael numbers},
Bulletin of the London Mathematical Society, 50 (5), 791--800, 2018.

\end{thebibliography}
